\documentclass[11pt,leqno]{amsart}
\usepackage[T1]{fontenc}
\usepackage{lmodern,amsmath,amsthm,amssymb,mathtools}
\usepackage{amscd,needspace,tikz}
\tikzset{paper/.style={font=\small,line cap=round,
          line join=round,inner sep=1.8pt}}
\usepackage[expansion=false]{microtype}
\usepackage[letterpaper,textwidth=6.12in,textheight=9.30in,centering]{geometry}
\usepackage[hidelinks]{hyperref}
\hypersetup{pdftitle={On simple C*-algebras of real rank zero},
  pdfauthor={Qingnan An, Guihua Gong, Zhichao Liu}}
\newtheorem{mainthm}{Theorem}

\newtheorem{lemma}{Lemma}[section]
\newtheorem{theorem}[lemma]{Theorem}
\newtheorem{proposition}[lemma]{Proposition}
\newtheorem{corollary}[lemma]{Corollary}
\theoremstyle{definition}
\newtheorem{remark}[lemma]{Remark}
\newtheorem{definition}[lemma]{Definition}
\makeatletter
\renewcommand{\subsection}{\@startsection{subsection}{2}{\z@}%
  {-2.3ex plus -.5ex minus -.2ex}{.65ex plus .15ex}%
  {\normalfont\itshape}}
\makeatother
\newcommand{\step}[1]{\par\smallskip\noindent\emph{Step~#1.}\enspace\ignorespaces}
\newcommand{\HH}{\mathcal H}
\DeclareMathOperator{\dist}{dist}
\newcommand{\RR}{\operatorname{RR}}
\newcommand{\sr}{\operatorname{sr}}
\numberwithin{equation}{section}
\newcommand{\C}{\mathbb C}
\newcommand{\Z}{\mathbb Z}
\newcommand{\N}{\mathbb N}
\newcommand{\U}{\mathrm U}
\newcommand{\ii}{\mathrm i}
\newcommand{\eps}{\varepsilon}
\newcommand{\K}{\mathcal K}
\newcommand{\PP}{\mathbb{RP}^2}
\newcommand{\FF}{\mathcal F}
\newcommand{\JS}{\mathcal Z}
\newcommand{\sa}{\mathrm{sa}}
\DeclareMathOperator{\diag}{diag}

\DeclareMathOperator{\spn}{span}
\DeclareMathOperator{\supp}{supp}

\newcommand{\Mcal}{\mathcal M}
\newcommand{\Ftwo}{\mathbb Z/2\mathbb Z}
\newcommand{\ran}{\operatorname{ran}}
\allowdisplaybreaks[1]
\newcommand{\Ord}{\mathcal R}
\newcommand{\R}{\mathbb R}
\newcommand{\OO}{\mathcal O}
\newcommand{\id}{\mathrm{id}}
\newcommand{\one}{\mathbf{1}}
\newcommand{\D}{\mathcal D}
\newcommand{\B}{\mathcal B}
\newcommand{\J}{\mathcal J}
\newcommand{\Blk}{\mathcal C}
\newcommand{\up}{\mathrm{up}}
\DeclareMathOperator{\Diag}{Diag}
\DeclareMathOperator{\rank}{rank}
\DeclareMathOperator{\GL}{GL}
\DeclareMathOperator{\Off}{off}

\title[On simple $C^*$-algebras of real rank zero]{On simple $C^*$-algebras of real rank zero}
\author{Qingnan An}
\address{School of Mathematics and Statistics, Northeast Normal University, Changchun, 130024, China}
\email{qingnanan1024@outlook.com}
\author{Guihua Gong}
\address{School of Mathematics, University of Finance and Economics, Shanghai, 200433, China}
\email{ghgong@gmail.com}
\author{Zhichao Liu}
\address{School of Mathematical Sciences, Dalian University of Technology, Dalian, 116024, China}
\email{lzc.12@outlook.com}
\date{}

\begin{document}
\raggedbottom

\begin{abstract}
We construct a minimal homeomorphism whose crossed product
is a simple, separable, unital, approximately subhomogeneous
$C^*$-algebra of real rank zero and stable rank one with
an ordered $K_0$-group which is not weakly unperforated.
We also construct a simple, separable, unital, nuclear $C^*$-algebra
of real rank zero containing a nonzero finite projection whose
direct sum with itself is properly infinite. These examples
answer two questions of R\o rdam on weak unperforation of $K_0$ and
the dichotomy between stable finiteness and pure infiniteness.
\end{abstract}
\maketitle
\markboth{On simple $C^*$-algebras of real rank zero}%
{On simple $C^*$-algebras of real rank zero}

\section{Introduction}

Every nonzero hereditary subalgebra of a $C^*$-algebra of
real rank zero contains a nonzero projection \cite{BP}.
Consequently, a simple $C^*$-algebra of real rank zero is
purely infinite if and only if each of its nonzero projections
is infinite. The question of whether such an algebra is either
stably finite or purely infinite thus concerns the behavior of
finite projections under matrix amplification.

Cuntz \cite{Cun} asked whether a simple $C^*$-algebra can
contain both a nonzero finite projection and an infinite
projection. R\o rdam constructed a simple, separable, unital,
nuclear $C^*$-algebra with this property
\cite[Theorem~6.10 and Corollary~7.1]{Ror}. He subsequently
showed that his examples have nonzero real rank \cite{RorRR}.
The case of real rank zero was raised in
\cite[Question~7.6]{Ror}.

A second question concerns comparison in the stably finite case.
In the presence of cancellation, weak unperforation of $K_0$
allows one to deduce $p\precsim q$ from a strict inequality
$n[p]<n[q]$. Villadsen \cite{V} constructed simple approximately
homogeneous algebras for which this implication fails.
R\o rdam asked whether real rank zero forces weak unperforation
of the ordered $K_0$-group of a simple $C^*$-algebra, and
whether it forces the dichotomy above
\cite[Questions~1 and~2]{R05}. We answer both questions in the
negative, even for nuclear algebras. In each example, it suffices
to take two copies of a projection.

\begin{mainthm}\label{thm:main}
There is a minimal homeomorphism $T$ of an infinite compact
metrizable space $X$ such that
$$
                       A=C(X)\rtimes_T\Z
$$
is a simple, separable, unital, approximately subhomogeneous
\textup{(ASH)} $C^*$-algebra of real rank zero and stable rank one.
The ordered group $K_0(A)$ is not weakly unperforated.
In fact, there is an $x\in K_0(A)$ such that
$$
                   x\notin K_0(A)^+,\qquad 2x=[1_A]>0 .
$$
\end{mainthm}

\begin{mainthm}\label{main}
There is a simple, separable, unital, nuclear $C^*$-algebra $B$
of real rank zero such that $1_B$ is properly infinite and $B$
contains a nonzero finite projection $e$ with $e\oplus e$
properly infinite.
\end{mainthm}

By Gong, Jiang and Su \cite[Theorem~1(a)]{GJS}, the algebra in
Theorem~\ref{thm:main} does not absorb the Jiang--Su algebra.
Thus, Theorems~\ref{thm:main} and~\ref{main} give negative answers
to Problems~XXX and~XXIX, respectively, of Schafhauser, Tikuisis
and White \cite{STW}. The algebra in Theorem~\ref{main} also
fails weak cancellation and stable weak cancellation
(Corollary~\ref{swc}), answering \cite[Problem~LX(1)]{STW}.

The ASH assertion in Theorem~\ref{thm:main} is a consequence
of a general result on minimal homeomorphisms.

\begin{mainthm}\label{thm:C}
Let $T$ be a minimal homeomorphism of an infinite compact
metrizable space $X$. If $C(X)\rtimes_T\Z$ has real rank zero,
then $C(X)\rtimes_T\Z$ is ASH.
\end{mainthm}

Both constructions use the complexification $\lambda$ of the
tautological line bundle over $\PP$. Two copies of $\lambda$
have trivial sum. On the other hand, the sum of its pullbacks
from distinct coordinates of a product of projective planes
contains no trivial line bundle (Lemma~\ref{lem:bundle}).

For Theorem~\ref{thm:main}, we use a modification of the subshift
of Giol and Kerr \cite{GK}. Its long words contain sufficiently
many independent coordinates to obstruct comparison. To obtain
real rank zero, we pass to successive minimal skew products.
The resulting factor map admits a continuous section, so the
families of points used to test comparison lift to the extension.
In the proof of Theorem~\ref{thm:C}, we modify the rotation argument
of Lin and Phillips \cite{LP}. Keeping the angle constant on each
return interval preserves the preceding subalgebra at each
stage. We obtain simultaneous increasing decompositions of
the crossed product and its orbit-breaking subalgebra.

For Theorem~\ref{main}, we use R\o rdam's comparison of a projection
with finite sums of translates of another projection \cite{Ror}.
We realize the translates by an endomorphism of a quotient of an
algebra of matrix families. The endomorphism moves the matrix
positions so that distinct iterates use disjoint sets of bundle
coordinates. A bound on the number of columns through which the
matrices factor across each cut permits a subdivision argument
for nuclearity and stable rank one. To prove real rank zero, we use
a diagonal change of scale to obtain two equivalent projections
with estimates of opposite sign. To make the inductive limit
simple, we lift the endomorphism to an extension by an AF algebra
and add a homomorphism which sends each nonzero element to a
full element.
A single projection in the quotient bounds the
contribution of this homomorphism to the comparison.

In Section~\ref{sec:extension}, we prove Theorem~\ref{thm:C} and
construct the minimal extensions used in Section~\ref{obstruction}
to prove Theorem~\ref{thm:main}. Section~\ref{sec:crossed} reduces
Theorem~\ref{main} to a comparison in the coefficient algebra of
an odometer crossed product. We construct the endomorphism in
Section~\ref{sec:ordered}, establish the required properties of
the quotient in Sections~\ref{sec:subdivision} and~\ref{sec:ranks},
and lift the endomorphism in Section~\ref{sec:extensionAF}.
Section~\ref{sec:limit} completes the proof of Theorem~\ref{main}
and gives two consequences concerning cancellation and finite
corners.

\section{Preliminaries}

We write $\N=\{1,2,\ldots\}$, $\N_0=\N\cup\{0\}$ and denote by $\K$ the algebra of
compact operators on a separable infinite-dimensional Hilbert space.
All tensor products of $C^*$-algebras are spatial. Inner products
are linear in the second variable.

\subsection{Projections and ranks}

Write $M_{m,n}(A)$ for the $m$-by-$n$ matrices over $A$,
$M_n(A)=M_{n,n}(A)$ and $M_\infty(A)=\bigcup_nM_n(A)$,
with the inclusions $a\mapsto\diag(a,0)$. We use
$a^{\oplus k}$ for the direct sum of $k$ copies of $a$
and $0_n,1_n$ for the zero and identity matrices of size $n$.

\begin{definition}
For projections $p\in M_n(A)$ and $q\in M_m(A)$ we write
$p\precsim q$ if there is $v\in M_{m,n}(A)$ with
$v^*v=p$ and $vv^*\le q$. If $v$ can be chosen with
$vv^*=q$, then $p$ and $q$ are Murray--von Neumann
equivalent, written $p\sim q$.

A projection $p\in A$ is \emph{full} if the closed two-sided ideal
generated by $p$ is $A$. It is \emph{infinite} if it is equivalent
to a proper subprojection of itself, and \emph{finite} otherwise.
A nonzero projection $p$ is \emph{properly infinite} if
$p\oplus p\precsim p$.

For a unital algebra, finiteness and proper infiniteness
refer to its unit. It is \emph{stably finite}
if every matrix algebra over it is finite. A simple $C^*$-algebra is \emph{purely infinite}
if each of its nonzero hereditary $C^*$-subalgebras contains an
infinite projection.
\end{definition}

\begin{remark}\label{full}
Let $A$ be a unital $C^*$-algebra. A projection $p\in A$
is full if and only if $1_A\precsim p^{\oplus k}$ for some
$k\ge1$. In a simple $C^*$-algebra every infinite projection
is properly infinite \cite[Proposition~2.1]{Ror}.
\end{remark}

\begin{definition}
For a projection $p$ over $A$, write $[p]$ for its class
in $K_0(A)$. The Murray--von Neumann monoid $V(A)$ consists
of the equivalence classes of projections in $M_\infty(A)$,
with addition given by direct sum. For unital $A$, its image
in $K_0(A)$ is $K_0(A)^+$.
An ordered group $G$ is \emph{weakly unperforated} if $nx>0$
implies $x>0$ for $x\in G$, $n\in\N$. Here $x>0$ means
$x\in G^+\setminus\{0\}$.
\end{definition}

\begin{definition}
Let $A$ be a unital $C^*$-algebra and let $A_{\sa}$ denote its
self-adjoint part. We say that $A$ has \emph{real rank zero},
written $\RR(A)=0$, if the invertible self-adjoint elements are
dense in $A_{\sa}$, and that $A$ has \emph{stable rank one},
written $\sr(A)=1$, if the invertible elements are dense in $A$.
If $A$ is nonunital, these conditions are imposed on its minimal
unitization.
\end{definition}

\begin{remark}\label{rem:ranks}
If $A$ is a unital $C^*$-algebra of stable rank one, then
cancellation of projections \cite[Proposition~6.5.1]{Bla} gives
\begin{equation}\label{eq:cancel}
 [p]\le [q]\ \text{in }K_0(A)
       \quad\Longleftrightarrow\quad p\precsim q
       \qquad(p,q\in M_\infty(A)\ \text{projections}).
\end{equation}
Real rank zero and stable rank one pass to matrix algebras,
hereditary subalgebras and inductive limits \cite{Bla,BP}.
If $A$ has real rank zero and $I$ is an ideal of $A$,
every projection in $A/I$ lifts to a projection in $A$
\cite{BP}. The same applies to the quotient of a projection
corner $pAp$ by $pIp$.

For $x=x^*$ we write $x_+=\max\{x,0\}$ and $x_-=(-x)_+$.
We use $1_F(x)$ for a spectral projection.
\end{remark}

\begin{lemma}[Brown {\cite[Theorem~1]{Bro}}]\label{browns}
Let $A$ be a unital $C^*$-algebra of real rank zero.
For $x=x^*\in A$ and $s>0$, there is a projection $P\in A$
such that
$$
           P(x-s)_+=(x-s)_+,\qquad P(-x-s)_+=0 .
$$
\end{lemma}

\begin{definition}
A $C^*$-algebra $A$ is \emph{subhomogeneous} if there is an
integer $n\ge1$ such that every irreducible representation of
$A$ has dimension at most $n$. We say that $A$ is
\emph{approximately subhomogeneous} (ASH) if it is an inductive
limit of subhomogeneous $C^*$-algebras.
\end{definition}

\subsection{Minimal systems and crossed products}

\begin{definition}
Let $X$ be a compact metrizable space and let $T\colon X\to X$
be a homeomorphism. The system $(X,T)$ is \emph{minimal} if the orbit
$\{T^nx:n\in\Z\}$ is dense in $X$ for each $x\in X$.
A \emph{factor map} from $(X,T)$ onto $(Y,R)$ is a continuous
surjection $\rho\colon X\to Y$ satisfying $\rho T=R\rho$.
In this case $(Y,R)$ is a \emph{factor} of $(X,T)$, and
$(X,T)$ is an \emph{extension} of $(Y,R)$.
A \emph{continuous section} of $\rho$ is a continuous map
$s\colon Y\to X$ with $\rho s=\id_Y$.
\end{definition}

\begin{definition}
Let $R$ be a homeomorphism of a compact metrizable space $Y$
and let $\U(r)$ denote the unitary group of $M_r(\C)$.
For a continuous map $c\colon Y\to\U(r)$, the \emph{skew product}
of $R$ by $c$ is the homeomorphism
$$
        R_c\colon Y\times\U(r)\longrightarrow Y\times\U(r),
        \qquad R_c(y,g)=(Ry,c(y)g).
$$
The projection onto $Y$ is a factor map from
$(Y\times\U(r),R_c)$ onto $(Y,R)$.
\end{definition}

\begin{definition}
Let $T$ be a homeomorphism of a compact metrizable space $X$.
The crossed product $A(X,T)=C(X)\rtimes_T\Z$ is the universal
$C^*$-algebra generated by $C(X)$ and a unitary $u$ satisfying
$$
                       u^*fu=f\circ T\qquad(f\in C(X)).
$$
For $x\in X$, the \emph{regular representation} $\pi_x$ on
$\ell^2(\Z)$ is given on the standard orthonormal basis
$(e_j)_{j\in\Z}$ by
$$
        \pi_x(f)e_j=f(T^jx)e_j,\qquad \pi_x(u)e_j=e_{j+1}.
$$
A Laurent polynomial of \emph{width at most $w$} is an element
of the form $a=\sum_{|n|\le w}u^nf_n$ with $f_n\in C(X)$.
\end{definition}

We write $S$ for the bilateral shift $\pi_x(u)$. For a Laurent
polynomial $a$ as above, its matrix entries are
$$
       \langle e_i,\pi_x(a)e_j\rangle=f_{i-j}(T^jx),
       \qquad f_n=0\quad(|n|>w).
$$
The representations $\pi_x$ are jointly faithful since $\Z$
is amenable. A factor map induces an embedding of crossed products
by pullback of functions and identification of the implementing
unitaries. We use the same notation for the matrix amplifications
of these maps. Intervals of indices are understood to be intersected
with $\Z$.

\begin{definition}\label{orbit}
Let $T$ be a homeomorphism of a compact metrizable space $X$
and let $y\in X$. We identify $C_0(X\setminus\{y\})$ with the ideal
of functions in $C(X)$ vanishing at $y$. The \emph{orbit-breaking
algebra} at $y$ is the $C^*$-subalgebra
$$
         B_y=C^*\big(C(X),uC_0(X\setminus\{y\})\big)
                    \ \subset\ A(X,T).
$$
\end{definition}

\begin{definition}\label{odometer}
Let $2\le L_1<L_2<\cdots$ be integers such that $L_n\mid L_{n+1}$.
The translation $\tau(t)=t+1$ on the compact group
$$
                 \Omega=\varprojlim_n\Z/L_n\Z
$$
is called an \emph{infinite odometer} \cite[p.~47]{DK}. Here the
connecting maps are reduction modulo $L_n$. Write $t_n$ for the
representative of the $n$-th coordinate of $t$ in
$\{0,\ldots,L_n-1\}$.
\end{definition}

The sets $\{t\in\Omega:t_n=j\}$ form a basis
for the topology of $\Omega$, since $t_n$ determines all
earlier coordinates. Every orbit meets each such set exactly once
in any $L_n$ consecutive iterates. Hence, $\tau$ is minimal.

Suppose that $\rho\colon (X,T)\to(\Omega,\tau)$ is a factor map,
and write $\rho_n$ for its $n$-th coordinate. For $m=L_n$
set $Y_m=\rho_n^{-1}(0)$. The equality
$\rho_n(Tx)=\rho_n(x)+1$ gives the clopen partition
$$
 X=\bigsqcup_{j=0}^{m-1}T^jY_m,\qquad
 T^jY_m=\rho_n^{-1}(j),\qquad T^mY_m=Y_m .
$$
In particular, $m$ is the first return time of every point of
$Y_m$ to $Y_m$. If $T$ is minimal, then $T^m|_{Y_m}$
is minimal, since the orbit of $y\in Y_m$ meets $Y_m$
precisely at the iterates $T^{km}y$, $k\in\Z$.

\begin{lemma}\label{return}
Let $Y_m$ be the inverse image of zero under the cyclic factor
of order $m$. Write $u_m$ for the unitary
implementing $T^m$ on $Y_m$. There is an isomorphism
\begin{equation}\label{eq:tower}
      A(X,T)\ \cong\ M_m\big(A(Y_m,T^m)\big)
\end{equation}
under which $f\in C(X)$ and $u$ correspond, respectively, to
$$
 \diag\big(f|_{Y_m},(f\circ T)|_{Y_m},\ldots,
                   (f\circ T^{m-1})|_{Y_m}\big)
 \quad\text{and}\quad
 \begin{pmatrix}
  0&0&\cdots&u_m\\
  1&0&\cdots&0\\
  &\ddots&\ddots&\vdots\\
  0&&1&0
 \end{pmatrix}.
$$
\end{lemma}
\begin{proof}
Set $e=1_{Y_m}$. The elements $u^ieu^{-j}$, $0\le i,j<m$,
are matrix units whose diagonal sum is $1$. The associated
isomorphism sends $a$ to $(eu^{-i}au^je)_{i,j=0}^{m-1}$.
In particular, $eu^ke=0$ unless $m\mid k$. Compression of
Laurent polynomials gives
$$
        eA(X,T)e=C^*(C(Y_m),eu^me).
$$
The covariant pair on the right induces a surjection from
$A(Y_m,T^m)$ onto the corner. For $y\in Y_m$, restriction of
$\pi_y$ to the corner on $\ell^2(m\Z)$ gives the regular
representation of $(Y_m,T^m)$ at $y$, proving injectivity.
The formulas for $f$ and $u$ now follow by multiplication.
\end{proof}

\begin{remark}\label{rem:towers}
Under \eqref{eq:tower} the restriction of $\pi_y$, $y\in Y_m$, to
$M_m(C(Y_m))$ acts on the span of the basis vectors with indices
in $[km,(k+1)m)$ by evaluation at $T^{km}y$. For a later term $L=mN$ of the sequence, the return map $T^m$
on $Y_m$ has the clopen partition
$$
                     Y_m=\bigsqcup_{j=0}^{N-1}T^{jm}Y_L.
$$
Then the second application of \eqref{eq:tower} groups $N$
successive intervals of length $m$. Both identifications are
compatible with pullback, since the characteristic functions
of the bases and the implementing unitaries pull back to the
corresponding elements of the extension.
\end{remark}

\subsection{A line bundle over the real projective plane}

Let $\lambda$ be the complex line bundle over $\PP$ with fiber
$\lambda_{\mathbb R v}=\C v$ for $v\in S^2\subset\mathbb R^3$.
Write $a$ for the generator of
$H^1(\PP;\Ftwo)$. As a real vector bundle, $\lambda$ is the
sum of two copies of the tautological real line. Hence, its total
Stiefel--Whitney class is
$$
 w(\lambda_{\mathbb R})=(1+a)^2=1+a^2,\qquad
 H^*(\PP;\Ftwo)=(\Ftwo)[a]/(a^3)
$$
by \cite[\S4]{MS}. To trivialize the complex bundle
$\lambda\oplus\lambda$, set
$$
 U(v)=\begin{pmatrix}
     v_1+\ii v_2&-v_3\\ v_3&v_1-\ii v_2
 \end{pmatrix}.
$$
Since $U(v)$ is unitary and $U(-v)=-U(v)$, the isomorphism
$w\mapsto v\otimes U(v)w$ from $\C^2$ onto
$\lambda_{\mathbb R v}\otimes\C^2$ depends only on the line
$\mathbb R v$. In this trivialization the first summand of
$\lambda\oplus\lambda$ corresponds to the projection
$$
                 \beta(\mathbb R v)=U(v)^* e_{1,1} U(v)\in M_2(\C).
$$
We use $\one^k$ to denote a trivial complex bundle of rank $k$.

\begin{lemma}\label{lem:bundle}
Let $\lambda_i$ be the pullback of $\lambda$ under the $i$-th
coordinate projection of $(\PP)^r$. For $a,k\ge0$,
$$
 \one^a\lhook\joinrel\longrightarrow
          \left(\bigoplus_{i=1}^r\lambda_i\right)\oplus\one^k
                 \quad\Longrightarrow\quad a\le k ,
$$
where the arrow denotes an embedding of complex vector bundles.
\end{lemma}
\begin{proof}
Let $\xi$ be the orthogonal complement of the image of $\one^a$, and let $a_i$ be the
pullback of the generator of $H^1(\PP;\Ftwo)$ by the $i$-th
coordinate map. By the Whitney product formula and the K\"unneth
formula over $\Ftwo$,
$$
                  w_{2r}(\xi_{\mathbb R})
                       =\prod_{i=1}^r a_i^2\ne0 .
$$
Hence, $2(r+k-a)\ge2r$, as desired.
\end{proof}

\Needspace{13\baselineskip}
\section{Real rank zero and approximate subhomogeneity}
\label{sec:extension}

\subsection{Minimal extensions and self-adjoint completions}

\begin{proposition}\label{thm:extension}
Let $T_0$ be a minimal homeomorphism of a compact metrizable space
$X_0$. Suppose that $(X_0,T_0)$ has an infinite odometer as a factor.
There are positive integers $r_1,r_2,\ldots$ and a minimal homeomorphism
$T$ of
$$
 X=X_0\times\prod_{j=1}^\infty\U(r_j)
$$
such that the coordinate projection $X\to X_0$ is a factor map and
$C(X)\rtimes_T\Z$ has real rank zero. The factor map admits
a continuous section.
\end{proposition}

For a Laurent polynomial of width $w$, only the first and
last $w$ rows of a long return interval meet adjacent intervals.
We shall complete a self-adjoint matrix to an invertible
self-adjoint matrix by adjoining a number of rows and columns
depending only on the size of this boundary.
The unitary $W(h,B)$ below acts on the boundary coordinates.
A Schur complement reduces the completion problem to finding
a multiplicative commutator within distance two of this unitary.

Let $A$ be a unital $C^*$-algebra, $h=h^*\in M_s(A)$ and
$B\in M_{s,r}(A)$. Suppose that $Z=h+\ii BB^*$ is invertible. Set
$$
 R(h,B)=B^*Z^{-1}B,\qquad W(h,B)=1_r-2\ii R(h,B).
$$
Writing $R=R(h,B)$, we obtain from the resolvent identity
$$
 R-R^*=B^*\big(Z^{-1}-(Z^*)^{-1}\big)B
       =-2\ii R^*R=-2\ii RR^*.
$$
Thus, $W(h,B)$ is unitary and $\|R\|\le1$.
For $C=C^*\in M_r(A)$ with $\|C\|<1$, set $\widehat h=h+BCB^*$.
Since $\|CR\|<1$, the matrix $1_r+CR$ is invertible.
Direct multiplication gives
$$
 (\widehat h+\ii BB^*)^{-1}
 =Z^{-1}-Z^{-1}B(1_r+CR)^{-1}CB^*Z^{-1}.
$$
Applying the resolvent identity once more yields
$R(\widehat h,B)-R=-R(\widehat h,B)CR$. As both
$R(\widehat h,B)$ and $R$ are contractions,
\begin{equation}\label{eq:pert}
             \|W(\widehat h,B)-W(h,B)\|\le 2\|C\|.
\end{equation}

\begin{lemma}\label{lem:completion}
Let $A$ be a unital $C^*$-algebra and let $h=h^*\in M_s(A)$
and $B\in M_{s,r}(A)$ be such that $h+\ii BB^*$ is invertible.
Suppose that $a,b\in M_r(A)$ are unitaries satisfying
$$
                  \|W(h,B)-aba^*b^*\|<2 .
$$
Then there exist $Y\in M_{s,2r}(A)$ and $D=D^*\in M_{2r}(A)$
such that
$$
                  H=\begin{pmatrix}h&Y\\Y^*&D\end{pmatrix}
                  \quad\text{is invertible in }M_{s+2r}(A).
$$
Consequently, $\diag(h,0_{2r})$ is a norm limit of invertible
self-adjoint elements of $M_{s+2r}(A)$.
\end{lemma}

\begin{proof}
Write $Z=h+\ii BB^*$ and $W=W(h,B)$. Set
$$
 F=\begin{pmatrix}B&0\\ 1&-a\\ 1&-1\end{pmatrix},\qquad
 L=\begin{pmatrix}
      Z&0&0\\
      2\ii B^*&2\ii&0\\
      2\ii B^*&2\ii(1+a^*)&2\ii
    \end{pmatrix},\qquad
 K=\begin{pmatrix}1&b\\-b^*&1\end{pmatrix}.
$$
Here the scalar entries in the lower blocks denote multiples of $1_r$.
Both $L$ and $K$ are invertible, and
$$
       L-L^*=2\ii FF^*,\qquad K^{-1}=\tfrac12K^*,\qquad
       K^{-1}+(K^{-1})^*=1_{2r}.
$$
For $H=L-2\ii FK^{-1}F^*$ these identities give
$$
 \begin{aligned}
 H-H^*&=L-L^*-2\ii F\big(K^{-1}+(K^{-1})^*\big)F^*=0,\\
 H_{11}&=Z-2\ii B(K^{-1})_{11}B^*=Z-\ii BB^*=h .
 \end{aligned}
$$

Taking the two Schur complements in
$$
                    \begin{pmatrix} L&2\ii F\\ F^*&K\end{pmatrix}
$$
shows that $H$ is invertible if and only if
$K-2\ii F^*L^{-1}F$ is invertible. Solving $LX=2\ii F$
by rows gives
$$
 X=\begin{pmatrix}2\ii Z^{-1}B&0\\ W&-a\\ -a^*W&a\end{pmatrix},
 \qquad
 F^*X=\begin{pmatrix}1-a^*W&0\\0&1-a\end{pmatrix}.
$$
The Schur complement of $a$ in
$$
                K-F^*X=\begin{pmatrix}a^*W&b\\-b^*&a\end{pmatrix}
$$
is $a^*W+ba^*b^*=a^*(W+aba^*b^*)$.
Writing $v=aba^*b^*$, we have
$$
 W+v=2v\big(1_r+\tfrac12v^*(W-v)\big),\qquad
              \|\tfrac12v^*(W-v)\|<1 .
$$
This proves the invertibility of $H$. For each $t>0$ the matrix
$$
 \begin{pmatrix}1_s&0\\0&t1_{2r}\end{pmatrix}
 H
 \begin{pmatrix}1_s&0\\0&t1_{2r}\end{pmatrix}
 =\begin{pmatrix}h&tY\\tY^*&t^2D\end{pmatrix}
$$
is invertible and self-adjoint. Letting $t\downarrow0$ proves the
last assertion.
\end{proof}

\subsection{Minimal skew products}

Let $R$ be a minimal homeomorphism of an infinite compact
metrizable space $Y$, and let $c\in C(Y,\U(r))$. For
$\eta>0$ we construct $c'$ within $\eta$ of $c$ for which
$R_{c'}$ is minimal. We use the operator norm metric on $\U(r)$
and the maximum metric on the product.

For $\delta>0$, let $\mathcal U_\delta$ consist of the
cocycles for which the first $M+1$ points of every forward orbit
form a $\delta$-net for some common $M$, using open balls.
Compactness and continuity of finite products imply that
$\mathcal U_\delta$ is open. To prove density, fix $y\in Y$ and take a finite $\delta/4$-net $(y_j,g_j)_{j=1}^d$ in
$Y\times\U(r)$. Starting at $n_0=0$, choose $n_j>n_{j-1}$
such that
$$
 d_Y(R^{n_j}y,y_j)<\delta/4,\qquad
                    n_j-n_{j-1}> \pi/\eta .
$$
This is possible by minimality. We change the cocycle along the
first $n_d$ points of this orbit so that the successive products
at $n_j$, starting with the identity, are precisely $g_j$.

Indeed, write $a=n_{j-1}$, $m=n_j-a$, and let $A_0=1_r$,
$A_{\ell+1}=c(R^{a+\ell}y)A_\ell$ for $0\le\ell<m$. Set $g_0=1_r$.
Choose a self-adjoint matrix $H$ with $\|H\|\le\pi$ and
$\exp(\ii H)=A_m^*g_jg_{j-1}^*$. Prescribe
$$
        c_1(R^{a+\ell}y)=c(R^{a+\ell}y)A_\ell
                          \exp(\ii H/m)A_\ell^*,\qquad 0\le\ell<m.
$$
The product over the first $\ell$ steps of this segment is
$A_\ell\exp(\ii\ell H/m)$. Thus, the final value is $g_j$ if the
initial value is $g_{j-1}$. The change is at most $\pi/m$.
All the orbit points used are distinct. Take disjoint neighborhoods
of these finitely many points and continuous functions supported
there, with values in $[0,1]$ and equal to one at the respective
points. Replacing $H$ by the corresponding function times $H$
in the right multiplier extends the prescription continuously,
with $\|c_1-c\|_\infty<\eta$.

By continuity the first $n_d+1$ points over every $z$ in a
neighborhood $O$ of $y$, starting at $1_r$, form a
$3\delta/4$-net. Right translation is isometric, so this holds
for every initial group coordinate. A finite union of $R^{-j}O$,
$j\ge0$, covers $Y$. Hence, there is a common $M$ for which
the first $M+1$ iterates from every point form a $\delta$-net.
Then $c_1\in\mathcal U_\delta$. By the Baire category theorem
$\bigcap_{k\ge1}\mathcal U_{1/k}$ is dense in $C(Y,\U(r))$.
Every cocycle in the intersection gives a minimal skew product.

\subsection{Approximation of a self-adjoint element}

\begin{lemma}\label{prop:one}
Suppose that $(X,T)$ is minimal with an infinite odometer factor.
For $a=a^*\in A(X,T)$ and $\eps>0$, there are $r\geq1$ and
a continuous $c\colon X\to\U(r)$ such that $T_c$ is minimal and
the image of $a$ in $A(X\times\U(r),T_c)$ is within $\eps$
of an invertible self-adjoint element.
\end{lemma}

\begin{proof}
By approximation and rescaling, we may assume that $a$ is a
self-adjoint Laurent polynomial of norm at most one and of width
at most $w$. If $a$ is invertible, the assertion follows by
choosing any minimal skew product. We may therefore assume that
$0\in\sigma(a)$. Fix $0<\delta<\min\{\eps/5,1/4\}$.

\step{1} Following the localization argument in
\cite[Lemma~4.1]{Su}, we find a return time $m$ and a rank-one
projection $P\in M_m(C(Y_m))$ with $\|aP\|\le\delta$.

Since the family $(\pi_x)_{x\in X}$ is faithful, there exist
$x\in X$ and a unit vector $\xi$ supported on
$[-s,s]$ with $\|\pi_x(a)\xi\|<\delta$.
Otherwise we would have $\pi_x(a^2)\ge\delta^2 1$ for every
$x\in X$, so $a^2\ge\delta^2 1$. Set $t=s+w+1$.
By continuity and freeness choose an open neighborhood $O$ of $x$
such that
$$
 \|\pi_z(a)\xi\|<\delta\quad(z\in O),\qquad
 O\cap T^jO=\varnothing\quad(0<|j|\le2t).
$$
By minimality the sets $T^{-j}O$, $j\ge t$, cover $X$.
By compactness choose $m=L_n>2t$ with
$$
      X=\bigcup_{j=t}^{m-1-t}T^{-j}O.
$$
On $Y=Y_m$ take a partition of unity $(f_j)_{j=t}^{m-1-t}$
subordinate to this cover. Define
$$
     v(y)=\sum_{j=t}^{m-1-t} f_j(y)^{1/2} S^j\xi .
$$
If $i\ne j$ and $f_i(y)f_j(y)>0$, then
$T^iy,T^jy\in O$ and $|i-j|>2t$. The intervals
$$
      [j-s-w,j+s+w],\qquad f_j(y)>0,
$$
are therefore pairwise disjoint and contained in $[1,m-1]$.
The vectors $v(y)$ belong to $\C^m$, satisfy
$\|v(y)\|=1$ and are orthogonal to $e_0$. Moreover,
$$
 \begin{aligned}
 \|\pi_y(a)v(y)\|^2
 &=\sum_{j=t}^{m-1-t} f_j(y)\|\pi_y(a)S^j\xi\|^2\\
 &=\sum_{j=t}^{m-1-t} f_j(y)\|\pi_{T^jy}(a)\xi\|^2<\delta^2 .
 \end{aligned}
$$
Let $P=vv^*\in M_m(C(Y))$. In the representation at $y\in Y$
the range of $P$ on $[km,(k+1)m)$ is spanned by
$S^{km}v(T^{km}y)$. Its image under $\pi_y(a)$ is supported
in the same interval. The range vectors for distinct intervals
therefore have orthogonal images. Then
$\|\pi_y(aP)\|\le\delta$ for every $y\in Y$.
Every orbit meets $Y$, and the representations along an orbit
are unitarily equivalent. Joint faithfulness now gives
$\|aP\|\le\delta$.

\step{2} We replace $a$ by $(1-P)a(1-P)$ and carry the range
of $P$ onto the last coordinate. The unitary
$1_m-(v-e_0)(v-e_0)^*$ interchanges $v$ and $e_0$.
Multiplying it on the left by a permutation matrix gives a unitary
$V\in M_m(C(Y))$ satisfying $Vv=e_{m-1}$.
With $\ell=m-1$, write
$$
 VaV^*=\begin{pmatrix}\widetilde h&z\\ z^*&b_0\end{pmatrix},
 \qquad V(1-P)a(1-P)V^*=\begin{pmatrix}\widetilde h&0\\0&0\end{pmatrix},
$$
where $\widetilde h\in M_\ell(A(Y,T^m))$ and
$$
       \|VaV^*-\diag(\widetilde h,0)\|
       \le\|aP\|+\|Pa(1-P)\|\le 2\delta .
$$
Since $m>w$, the matrix of $a$ connects each return interval
only to itself and its two neighbors. Both $V$ and $P$ preserve
each interval. Writing $u_m$ for the return unitary, amplified
by $1_\ell$, we obtain
$$
 \widetilde h=b_1+u_m d+d^*u_m^*,\qquad b_1=b_1^*,\quad
                 b_1,d\in M_\ell(C(Y)).
$$
To make the coefficient at distance two invertible, take
$$
         \eta=\delta/4,\qquad h=\widetilde h+\eta(u_m^2+u_m^{-2}).
$$
For the compression to a finite interval, the first two block
coordinates of a vector in the kernel then determine the others
recursively.

\step{3} Only the first two and the last two $\ell$-dimensional blocks of a
long interval can interact with its complement. Then the boundary
has dimension $r=4\ell$, independent of the length $N$ of the
interval. Take the first later term $L=mN$ of the odometer sequence with
$N>2r$, so that the $N$ zero coordinates include the $2r$
required for the completion.
Set $Z=Y_L$ and $D=A(Z,T^L)$. Applying Remark~\ref{rem:towers} to $Y$ and permuting
the matrix coordinates gives
$$
 \begin{aligned}
 M_m(A(Y,T^m))&\ \cong\ M_{mN}(D),\\
       \diag(h,0)&\ \longmapsto\ \diag(H,0_N),
                              \qquad H\in M_{\ell N}(D).
 \end{aligned}
$$
For $z\in Z$ write $\widehat b_j=b_1(T^{jm}z)$ and $d_j=d(T^{jm}z)$.
The compression of the regular representation of $h$ at $z$
to the indices $0,\ldots,N-1$ is
$$
 H_0(z)=
 \begin{pmatrix}
 \widehat b_0&d_0^*&\eta1_\ell&&&\\
 d_0&\widehat b_1&d_1^*&\eta1_\ell&&\\
 \eta1_\ell&d_1&\widehat b_2&\ddots&\ddots&\\
 &\eta1_\ell&\ddots&\ddots&d_{N-3}^*&\eta1_\ell\\
 &&\ddots&d_{N-3}&\widehat b_{N-2}&d_{N-2}^*\\
 &&&\eta1_\ell&d_{N-2}&\widehat b_{N-1}
 \end{pmatrix}.
$$
In particular $H_0\in M_{\ell N}(C(Z))$ and
$\|H_0\|\le\|H\|=\|h\|\le1+2\eta<2$.
Let $J\colon\C^r\to\C^{\ell N}$ be the isometry given by
$$
       J(\xi_1,\xi_2,\xi_3,\xi_4)
               =(\xi_1,\xi_2,0,\ldots,0,\xi_3,\xi_4),
          \qquad \xi_i\in\C^\ell .
$$
In the regular representation of $D$ at $z$, the diagonal
blocks of $H$ are $H_0(T^{kL}z)$, $k\in\Z$. Subtracting $H_0$
leaves only the terms joining the end of one interval to the beginning
of the next. In the decomposition
$2\ell+(N-4)\ell+2\ell$
this gives
$$
 H-H_0=\begin{pmatrix}
 0&0&C_{13}\\0&0&0\\ C_{13}^*&0&0
 \end{pmatrix}=JJ^*(H-H_0)JJ^*
 \qquad\text{for some } C_{13}\in M_{2\ell}(D).
$$
We scale $J$ so that the perturbation estimate \eqref{eq:pert}
applies. Then $H=H_0+BCB^*$, where
$$
        B=4J,\qquad C=\tfrac1{16}J^*(H-H_0)J,\qquad
        C=C^*,\quad \|C\|<\tfrac14 .
$$

\step{4} We claim that $H_0+\ii BB^*$ is invertible.
Fix $z\in Z$ and suppose that $(H_0(z)+\ii BB^*)\zeta=0$, with
$\zeta=(\zeta_j)_{j=0}^{N-1}$. Taking the imaginary part of
the quadratic form gives $\|B^*\zeta\|^2=0$. Then
$$
               H_0(z)\zeta=0,\qquad \zeta_0=\zeta_1=0.
$$
If $\zeta_0=\cdots=\zeta_{j+1}=0$ for $0\le j\le N-3$,
block row $j$ of $H_0(z)$ gives $\eta\zeta_{j+2}=0$.
Consequently $\zeta=0$. This proves invertibility over $C(Z)$.
Applying \eqref{eq:pert} to $H_0,B,C$ shows that $H+\ii BB^*$
is invertible over $D$ and that
$$
 \|W(H,B)-W_0\|<1/2,\qquad W_0=W(H_0,B)\in C(Z,\U(r)).
$$

\step{5} Apply the density assertion for minimal skew products to
$(Z,T^L)$. Choose $c_0\in C(Z,\U(r))$ with
$\|c_0-W_0\|_\infty<1$ such that $(T^L)_{c_0}$ is minimal.
Extend $c_0$ by
$1_r$ on $X\setminus Z$, and denote the extension by $c$.
Set
$$
       \widetilde X=X\times\U(r),\qquad
       \widetilde T=T_c,\qquad \widetilde Z=Z\times\U(r).
$$
For $z\in Z$ the points $T^jz$, $1\le j<L$, lie outside $Z$.
Hence,
$$
 \widetilde T^L(z,g)
 =(T^Lz,c(T^{L-1}z)\cdots c(Tz)c(z)g)=(T^Lz,c_0(z)g).
$$
The return map on $\widetilde Z$ is minimal. The sets
$\widetilde T^j\widetilde Z$, $0\le j<L$, partition
$\widetilde X$. That is, $\widetilde T$ is minimal.

The coordinate projection identifies $D$ with a subalgebra of
$\widetilde D=A(\widetilde Z,\widetilde T^L)$. Let $G(z,g)=g$
and denote by $u_L$ the return unitary amplified by $1_r$.
In $M_r(\widetilde D)$,
$$
             u_L^*G u_L=G\circ\widetilde T^L=c_0G .
$$
Since $\|W(H,B)-W_0\|<1/2$, we obtain
$$
 \|W(H,B)-u_L^*G u_L G^*\|
 \le \|W(H,B)-W_0\|+\|W_0-c_0\|_\infty<\tfrac32 .
$$
By Lemma~\ref{lem:completion}, with $a=u_L^*$ and $b=G$,
choose an invertible self-adjoint $H_1\in M_{\ell N+2r}(\widetilde D)$
within $\delta$ of $\diag(H,0_{2r})$. Then
$$
    H_2=\diag\big(H_1,\tfrac{\delta}{2}1_{N-2r}\big)
                   \in M_{\ell N+N}(\widetilde D)
$$
is invertible, self-adjoint and within $\delta$ of $\diag(H,0_N)$.

Let $\iota\colon A(X,T)\to A(\widetilde X,\widetilde T)$
be the inclusion induced by the coordinate projection and
$\iota_L\colon D\to\widetilde D$ the inclusion on the return
algebras. With $L=mN=\ell N+N$, let $\alpha$ and
$\widetilde\alpha$ denote the two successive tower isomorphisms
followed by the permutation in Step~3 for the respective systems.
The diagram
$$
\begin{CD}
 A(X,T) @>{\alpha}>> M_L(D)\\
 @V{\iota}VV @VV{\id_{M_L}\otimes\iota_L}V\\
 A(\widetilde X,\widetilde T) @>{\widetilde\alpha}>>
 M_L(\widetilde D)
\end{CD}
$$
commutes by Remark~\ref{rem:towers}, since the same permutation
is used for both towers.

Viewing $V$ in $A(X,T)$ via the first tower and identifying
$D$ with its image, Steps~2 and~3 now give
$$
  \big\|\widetilde\alpha\big(\iota(VaV^*)\big)
                   -\diag(H,0_N)\big\|\le 2\delta+2\eta .
$$
Thus, $\iota(V)^*\widetilde\alpha^{-1}(H_2)\iota(V)$ is invertible
and self-adjoint, and its distance from $\iota(a)$ is at most
$2\delta+2\eta+\delta<\eps$.
\end{proof}

\begin{proof}[Proof of Proposition~\ref{thm:extension}]
We construct minimal systems $(X_n,T_n)$ inductively, starting
with $(X_0,T_0)$. Once $(X_i,T_i)$ is defined, write
$A_i=A(X_i,T_i)$ and choose a sequence $(a_{i,j})_{j\ge1}$
in $(A_i)_{\sa}$ every tail of which is dense.
Enumerate the pairs $(i,j)$, $i\ge0$, $j\ge1$, in order of
increasing $i+j$. If $(i,j)$ is the $n$-th pair, then
$i<n$. Each extension retains the odometer factor. We may
therefore apply Lemma~\ref{prop:one} to the image of $a_{i,j}$
in $A_{n-1}$, with tolerance $2^{-j}$, to obtain a minimal
skew product on $X_n=X_{n-1}\times\U(r_n)$.

The inverse limit system on $X=X_0\times\prod_j\U(r_j)$
is minimal, since the inverse images of open sets from finite
stages form a basis. Cylinder functions and the common implementing
unitary give $A(X,T)=\overline{\bigcup_i A_i}$. The chosen
approximations therefore give real rank zero. Taking the identity
in each unitary coordinate gives a continuous section.
\end{proof}

\Needspace{18\baselineskip}
\subsection{The crossed product and the orbit-breaking subalgebra}

Let $T$ be a minimal homeomorphism of an infinite compact
metrizable space $X$. Take $A=C(X)\rtimes_T\Z$, fix $y\in X$
and let $B_y$ be as in Definition~\ref{orbit}. We prove
Theorem~\ref{thm:C} in the following more precise form.

\begin{theorem}\label{thm:ash}
Suppose that $\RR(A)=0$. There is an increasing sequence
of unital subhomogeneous subalgebras $A_n\subset A$ such that
$$
 A=\overline{\bigcup_n A_n},\qquad
 B_y=\overline{\bigcup_n(A_n\cap B_y)}.
$$
For each $n$ there are a subhomogeneous algebra $C_n$ and an
integer $N_n\ge1$ such that the inclusion $A_n\cap B_y\subset A_n$
is isomorphic to the inclusion
$$
 C_n\oplus M_{N_n}(\C)
      \ \subset\ C_n\oplus M_{N_n}(C(\mathbb T))
$$
given by the identity on $C_n$ and the constant functions on
the unit circle $\mathbb T$.
\end{theorem}

We first use real rank zero of $A$ to obtain a projection
in $B_y$ supported in a prescribed neighborhood of $y$ and
equal to one on a smaller neighborhood. We then modify the
rotation in \cite[proof of Lemma~4.2]{LP} so that the next
subalgebra contains the preceding one.

\subsection{The cut at a point}

For an open set $U$ in $X$, we regard $C_c(U)$ as a subalgebra
of $C(X)$ by extension by zero. Let $E$ be the projection of $\HH=\ell^2(\Z)$ onto
$\ell^2([1,\infty))$. For $R\in\mathcal B(\HH)$ set
$$
 \Off(R)=ER(1-E)+(1-E)RE
          =\tfrac12\big(R-(2E-1)R(2E-1)\big).
$$
Then $\Off$ is contractive. It vanishes on $\pi_y(B_y)$,
since the matrix entry of $\pi_y(uf)$ from $e_0$ to $e_1$
is zero when $f(y)=0$. For $b\in A$, $\Off(\pi_y(b))$ is
compact, since it is of finite rank for Laurent polynomials.

Suppose that the matrix
$F=(F_{i,j})$ is supported on $[-m,m]^2$. By aperiodicity, choose a neighborhood
$O$ of $y$ disjoint from $T^kO$ for $0<|k|\le 2m$, and
$0\le f\le1$ in $C_c(O)$ with $f(y)=1$. Take
\begin{equation}\label{eq:local}
 d=\sum_{i,j=-m}^m F_{i,j}u^ifu^{-j},\qquad
 \pi_z(d)=\sum_{k\in\Z}f(T^kz)S^kFS^{-k}\quad(z\in X).
\end{equation}
The second equality follows by applying both sides to $e_{\ell}$.
The nonzero terms act on disjoint intervals $[k-m,k+m]$, so
the sum converges strongly. Joint faithfulness gives $\|d\|\le\|F\|$.
At $z=y$ only the term at $k=0$ can meet both sides of the cut. So
$$
       \pi_y(d)=F+G,\qquad FG=GF=0,\qquad [G,E]=0 .
$$
Also $d=d^*$ if $F=F^*$.

It follows that
\begin{equation}\label{eq:dist}
                 \dist(b,B_y)=\|\Off(\pi_y(b))\|\quad(b\in A).
\end{equation}
Indeed, the right side is a lower bound. For a Laurent polynomial
$b$, use \eqref{eq:local} with $F=\Off(\pi_y(b))$.
Then $\Off(\pi_y(b-d))=0$. If $b-d=\sum_k u^kg_k$, this
says for $k>0$ that $g_k(T^jy)=0$ for $1-k\le j\le0$.
For a positive contractive approximate identity $(h_{\ell})$ of
$C_0(X\setminus\{y\})$, we obtain
$$
       (uh_{\ell})^kg_k=u^k\Big(\prod_{j=0}^{k-1}h_{\ell}\circ T^j\Big)g_k
                    \longrightarrow u^kg_k
$$
in norm. Apply the same argument to $(b-d)^*$ for $k<0$.
Thus, $b-d\in B_y$, and \eqref{eq:dist} follows by density.

Let $\mathcal C_y$ consist of those functions in $C(X)$ which
are constant on a neighborhood of each point of the orbit of $y$.
The neighborhood may depend on the point and on the function.
This algebra is invariant under $T$ and $T^{-1}$. Given a
closed set $K$ and an open set $U\supset K$, there is a
positive contraction in $\mathcal C_y$ equal to one on $K$
and supported in $U$. Indeed, let $f$ be an ordinary continuous
cutoff with these properties. Cover its values on the orbit of $y$
by an open set $O\subset\R$ of Lebesgue measure less than $1/2$.
The function
$$
            t\longmapsto
          \frac{|[0,t]\setminus O|}{|[0,1]\setminus O|}
            \qquad(0\le t\le1)
$$
is continuous, fixes the endpoints and is locally constant on
$O\cap[0,1]$. Composing it with $f$ gives the desired cutoff.
Then $\mathcal C_y$ is dense in $C(X)$ by the Stone--Weierstrass
theorem. Denote
$$
 \mathcal P_y=
 \Big\{b=\sum_{|k|\le \ell}u^kf_k:
          \ell\in\N_0,\ f_k\in\mathcal C_y,\ [\pi_y(b),E]=0\Big\}.
$$
By \eqref{eq:dist}, $\mathcal P_y\subset B_y$. This is a dense
$*$-subalgebra of $B_y$, since we may approximate a function
vanishing at $y$ by functions in $\mathcal C_y$ vanishing at $y$.

\begin{lemma}\label{lem:cuts}
If $D$ is the unital $C^*$-algebra generated by finitely many
elements of $\mathcal P_y$, then $D$ is subhomogeneous and
$D\subset\mathcal P_y$. There is an open neighborhood $V$ of
$y$ such that, whenever $T^jz\in V$, the two subspaces
corresponding to $(-\infty,j]$ and $[j+1,\infty)$ reduce
$\pi_z(D)$.
\end{lemma}
\begin{proof}
For each generator the finitely many possible entries across the
cut between $0$ and $1$ vanish at $y$, and hence throughout
some common neighborhood $V$ of $y$, by local constancy.
The assertion at $j$ follows from
$S^{-j}\pi_z(b)S^j=\pi_{T^jz}(b)$.

By minimality and compactness the gaps between successive visits
to $V$ are bounded by an integer $M$ independent of $z$.
Restricting the representations to the intervening intervals
embeds $D$ in a product of matrix algebras of sizes at most $M$.
Grouping equal sizes gives a finite direct sum of matrix algebras
over commutative algebras. Each pure state of $D$ extends to a
pure state of this product, so its cyclic representation has
dimension at most $M$.

For $d\in D$ the functions $f_k(z)=\langle e_k,\pi_z(d)e_0\rangle$
are continuous by uniform approximation and vanish for $|k|\ge M$.
Translation of the column at zero and joint faithfulness give
$d=\sum_{|k|<M}u^kf_k$. Fix $z_0$ on the orbit of $y$ and
two visits to $V$ at indices $a<0\le b$ for $z_0$. These
visits persist for $z$ near $z_0$. On making this neighborhood
smaller, the generator matrices on $(a,b]$ are constant there.
As the interval reduces the representations, the same holds for
every element of $D$, by norm closure. Reading the column at zero
gives $f_k\in\mathcal C_y$. Since $\pi_y(D)$ commutes with $E$,
we have $D\subset\mathcal P_y$.
\end{proof}

In particular, continuous functional calculus of a self-adjoint
element of $\mathcal P_y$ stays in $\mathcal P_y$. We say that
a projection $q\in A$ is supported in an open set $U$ if
$hq=q$ for some positive contraction $h\in C_c(U)$.

\begin{lemma}\label{lem:cutproj}
Suppose that $\RR(A)=0$. For each open neighborhood $U$ of $y$
there are a projection $q\in\mathcal P_y$ supported in $U$ and
an open neighborhood $U_0\subset U$ of $y$ such that
$$
                      qb=b\qquad(b\in C_c(U_0)).
$$
In particular, $\pi_y(q)e_0=e_0$.
\end{lemma}
\begin{proof}
Choose a positive contraction $f\in\mathcal C_y$ supported in
$U$ and equal to one on a neighborhood $U_0$ of $y$. Set
$$
              g=(4f-3)_+,\qquad h=\min\{4f,1\}.
$$
Lemma~\ref{browns}, applied in $A$ to $2f-1$ with $s=1/2$,
gives a projection $P$ such that
\begin{equation}\label{eq:cutoff}
                      Pg=g,\qquad hP=P .
\end{equation}
We conjugate $P$ by a unitary fixing $g$ and $1-h$ so
that the off-diagonal part at $y$ has norm less than $1/4$.

Write $P_0=\pi_y(P)=D_0+C$, where $C=\Off(P_0)$.
The diagonal part of $P_0^2=P_0$ gives $C^2=D_0-D_0^2$.
Then $C^2$ commutes with $P_0$ and $E$. Also
$$
                 \pi_y(g)C=\pi_y(1-h)C=0
$$
by taking the off-diagonal parts in \eqref{eq:cutoff} and its
adjoint. Since $C$ is compact,
$Q=1_{[1/64,\infty)}(C^2)$ has finite rank. It reduces $P_0$
and $E$, and $\pi_y(g)Q=\pi_y(1-h)Q=0$.
On $Q\HH$ choose a unitary conjugating the restriction of
$P_0$ to a diagonal projection in a basis diagonalizing $E$.
Write this unitary as $\exp(\ii H)$ on $Q\HH$, with $H=H^*=QHQ$
extended by zero. On $(1-Q)\HH$ the off-diagonal part already
has norm at most $1/8$. Hence,
$$
           \|\Off(e^{\ii H}P_0e^{-\ii H})\|\le1/8 .
$$

Let $F$ be the compression of $H$ to $[-m,m]$, extended by
zero, with $m$ so large that $\|F-H\|<1/32$. The coordinate
projection commutes with $\pi_y(g)$ and $\pi_y(h)$, so
$\pi_y(g)F=\pi_y(1-h)F=0$. For every nonzero row $i$ of $F$
we have $g(T^iy)=0$ and $h(T^iy)=1$. By local constancy we
may choose $O$ in \eqref{eq:local} so that these equalities
hold on $T^iO$ for every such row. The element $d=d^*$ in
\eqref{eq:local} then satisfies $gd=(1-h)d=0$. Consequently
$P'=e^{\ii d}Pe^{-\ii d}$ satisfies \eqref{eq:cutoff} in place
of $P$. Since $G=\pi_y(d)-F$ commutes with $F$ and $E$,
$$
 \begin{aligned}
 \dist(P',B_y)
   &=\|\Off(e^{\ii F}P_0e^{-\ii F})\|\\
   &\le 1/8+2\|F-H\|<1/4 .
 \end{aligned}
$$
Indeed, conjugation by $e^{\ii G}$ preserves the norm of the
off-diagonal part, and $\|e^{\ii F}-e^{\ii H}\|\le\|F-H\|$.

Choose $b=b^*\in\mathcal P_y$ with $\|b-P'\|<1/4$.
Since $P'g=g$ and $hP'=P'$, we have
$$
 \begin{aligned}
 P'&=2g-g^2+(h-g)P'(h-g),\\
 c&=2g-g^2+(h-g)b(h-g)\in\mathcal P_y,\qquad
                       \|c-P'\|<1/4 .
 \end{aligned}
$$
In particular, $1/2\notin\sigma(c)$. So
$q=1_{(1/2,\infty)}(c)$ belongs to $\mathcal P_y$ by
Lemma~\ref{lem:cuts}. If $h_0\in C_c(U)$ is a positive
contraction equal to one on $\supp(f)$, then $h_0c=c$.
Also $ca=a$ for $a\in C_c(U_0)$, since $g=h=1$ there.
Functional calculus gives $h_0q=q$ and $qa=a$, as desired.
\end{proof}

\subsection{Rotations on return intervals}

The projection $r$ in the next lemma specifies the corner
in which the rotation takes place. The support condition
\eqref{eq:rotate} ensures that subsequent rotations preserve
the matrix entries already constructed.

\begin{lemma}\label{lem:step}
Suppose that $\RR(A)=0$, and let $D$ be as in
Lemma~\ref{lem:cuts}. Let $r\in\mathcal P_y$ be a projection
with $rb=b$ for $b\in C_c(V_0)$, where $V_0$ is an open
neighborhood of $y$. Given $\eps>0$, there exist a unital
$C^*$-algebra $D'\supset D$ generated by finitely many elements
of $\mathcal P_y$, matrix units $(e_{i,k})_{i,k=1}^N$ in $D'$
and a unitary $W\in D'$ with the following properties.
Take $q=e_{N,N}$, $p=1-\sum_{i=1}^N e_{i,i}$ and $v=Wu$.
Then $\|W-1\|<\eps$, $q\le r$ and there is an open neighborhood
$U_0$ of $y$ such that $qb=b$ for all $b\in C_c(U_0)$.
Moreover,
\begin{gather}
 D\subset pD'p\oplus\spn\{e_{i,k}:1\le i,k\le N\},\qquad
                    pvp\in pD'p,                              \label{eq:retain}\\
 v=pvp+\sum_{i=1}^{N-1}e_{i+1,i}+uq,\qquad uqu^*=e_{1,1},      \label{eq:cycle}\\
 W-1=(uru^*-uqu^*)(W-1)(uru^*-uqu^*).                          \label{eq:rotate}
\end{gather}
\end{lemma}
\begin{proof}
\step{1} Take $V$ as in Lemma~\ref{lem:cuts}, with $V\subset V_0$.
Choose $m\ge2$ with $\pi/(2(m-1))<\eps$ and return times
$$
       -L=s_0<s_1<\cdots<s_m=0,\qquad T^{s_{\ell}}y\in V .
$$
Take $I_{\ell}=(s_{\ell-1},s_{\ell}]$ for $1\le \ell\le m$. For $z$ sufficiently
close to $y$, all these returns persist and the matrices of
$\pi_z(D)$ on the intervals $I_{\ell}$ agree with those of
$\pi_y(D)$. Indeed, it suffices to check the finitely many
generators on these reducing subspaces. By minimality, choose $N>L+1$
with $T^Ny$ in this neighborhood. Then the matrices of $\pi_y(D)$
on $I_{\ell}$ and $N+I_{\ell}$ agree under translation.

There is now a neighborhood $U$ of $y$ such that
$$
 T^{s_{\ell}}U,\ T^{N+s_{\ell}}U\subset V\quad(0\le \ell\le m)
$$
and the matrices of $\pi_z(D)$ on the intervals
$$
                  I_{\ell},\qquad N+I_{\ell},\qquad (0,N-L]
$$
are constant for $z\in U$. For the last interval use the visits
at $0$ and $N+s_0$. Shrink $U$ so that $T^jU$,
$-L\le j\le N$, are pairwise disjoint.

\step{2} Take $q$ as in Lemma~\ref{lem:cutproj} for $U$.
Since $U\subset V_0$, we have $q\le r$. Denote $q_j=u^jqu^{-j}$
for $-L\le j\le N$. These projections are mutually orthogonal,
since they are supported in the disjoint sets $T^jU$.
We show that the $q_j$ belong to $\mathcal P_y$ and construct
a partial isometry $w\in\mathcal P_y$ satisfying
$$
                         w^*w=q,\qquad ww^*=q_N .
$$
All the Laurent polynomials below have coefficients in
$\mathcal C_y$, by invariance under $T$ and $T^{-1}$.
It suffices to check the condition at the cut.
Now $[E,S]$ sends $e_0$ to $e_1$ and vanishes on
$e_0^\perp$. Since $\pi_y(q)e_0=e_0$, we have
$u(1-q)\in\mathcal P_y$. Its final projection is $1-q_1$, so
$q_1\in\mathcal P_y$ and $\pi_y(q_1)e_1=e_1$. Inductively,
$$
     uq_j\in\mathcal P_y\quad(1\le j<N),\qquad
     u^*q_j\in\mathcal P_y\quad(-L<j\le0).
$$
In the first case $\pi_y(q_j)$ annihilates $e_0$ by
orthogonality to $q$, and in the second it annihilates $e_1$
by orthogonality to $q_1$. Taking final projections proves the
first assertion.

By Alboiu and Lutley \cite[Theorem~3.35]{AL}, $B_y$ has stable
rank one. Here $y$ is nonisolated by minimality and infinitude
of $X$. Since $1-q\sim1-q_1$ in $B_y$, cancellation gives
$q\sim q_1\sim q_N$ in $B_y$. Approximate a partial isometry
implementing $q\sim q_N$ by an element of $\mathcal P_y$ and
compress it on the left by $q_N$ and on the right by $q$.
For a sufficiently close approximation $b$ so obtained, $b^*b$
and $bb^*$ are invertible in their respective corners. Then
$w=b(b^*b)^{-1/2}$, with inverse taken in $qB_yq$, has the
required properties by Lemma~\ref{lem:cuts}.

\step{3} Take $\theta_{-L}=\pi/2$ and
$$
        \theta_j=\frac{\pi}{2}\frac{m-\ell}{m-1}\qquad(j\in I_{\ell}).
$$
The angle $\theta_j$ pairs the positions $j$ and $N+j$.
The diagram illustrates the case $m=4$. Open circles mark the
first positions of the intervals at which the angle changes.
$$
\begin{tikzpicture}[paper,x=.65cm,y=.48cm]
 \foreach \t/\a/\b in {0/{-L}/{N-L},4/{s_1}/{N+s_1},7/{s_2}/{N+s_2},12/{s_3}/{N+s_3},15/{0}/{N}}{
   \draw[thin,black!42] (\t,0)--(\t,2.35);
   \draw (\t,-.13)--(\t,.13) (\t,2.22)--(\t,2.48);
   \node[above] at (\t,2.51) {$\a$};
   \node[below] at (\t,-.16) {$\b$};
 }

 \foreach \t in {0,2.35}{
   \draw (0,\t)--(15,\t);
   \foreach \j in {1,...,15} \fill (\j,\t) circle[radius=.85pt];
 }
 \foreach \j in {5,8,13}{
   \draw[densely dotted] (\j,0)--(\j,2.35);
   \foreach \t in {0,2.35} \draw[fill=white,line width=.65pt]
           (\j,\t) circle[radius=2pt];
 }
 \foreach \t/\a in {2/{\pi/2},5.89/{\pi/3},9.7/{\pi/6},14/0}
   \node[fill=white] at (\t,1.175) {$\a$};
 \node[left] at (-.8,2.35) {$j$};
 \node[left] at (-.8,1.175) {$\theta_j$};
 \node[left] at (-.8,0) {$N+j$};
\end{tikzpicture}
$$
Define
$$
 z_i=\begin{cases}
          u^{i-N}w, &1\le i\le N-L,\\[2pt]
          (\cos\theta_j)u^jq+(\sin\theta_j)u^jw,
                                    &i=N+j,\quad -L<j\le0 .
       \end{cases}
$$
For $1\le i\le N$, $u^{i-N}w=(u^{i-N}q_N)w$ belongs to
$\mathcal P_y$, by taking products of the adjoints of $uq_j$
from Step~2. Similarly $u^jq\in\mathcal P_y$ for $-L\le j\le0$.
Then $z_i\in\mathcal P_y$. Orthogonality of the translates gives
$$
          z_i^*z_k=\delta_{i,k}q,\qquad z_N=q,\qquad
                           z_1z_1^*=q_1 .
$$
Set $e_{i,k}=z_iz_k^*$, $e=\sum_{i=1}^N e_{i,i}$ and $p=1-e$.
We claim that
\begin{equation}\label{eq:commute}
                [e,D]=0,\qquad eDe\subset\spn\{e_{i,k}\}.
\end{equation}

For $d\in D$ let $d^I$ be its constant matrix on an interval
$I$ of Step~1. Then
$$
                du^jq=\sum_{k\in I}d^I_{k,j}u^kq\qquad(j\in I).
$$
In fact, write $d=\sum_t u^tf_t$ by Lemma~\ref{lem:cuts}.
On $U$, $f_{k-j}\circ T^j$ equals $d^I_{k,j}$ for $k\in I$
and is zero for $k\notin I$. This proves the formula with $q$
replaced by any function in $C_c(U)$. Take such a function
$h$ with $hq=q$ and multiply by $q$ on the right.
For $j\in I_{\ell}$ the expression $u^jw=u^{N+j}q(u^{-N}w)$
gives the corresponding formula on $N+I_{\ell}$. As the two matrices
agree and the angle is constant on $I_{\ell}$, we obtain
$$
                dz_{N+j}=\sum_{k\in I_{\ell}}d^{I_{\ell}}_{k,j}z_{N+k}
                                  \qquad(j\in I_{\ell}).
$$
The same computation on $(0,N-L]$ applies to the first $N-L$
columns. Then every $dz_i$ is a scalar linear combination of
the $z_k$. Applying this also to $d^*$ gives \eqref{eq:commute}.

\step{4} We change the angle only at the beginning of an interval.
For $-L<j\le0$
set $Z_j=(u^jq,\ u^jw)$. Then $Z_j^*Z_j=\diag(q,q)$ and
$Z_jZ_j^*=q_j+q_{N+j}$. In this corner take the unitary
$$
 Z_j
 \begin{pmatrix}
  \cos t_j&-\sin t_j\\ \sin t_j&\cos t_j
 \end{pmatrix}Z_j^*,\qquad t_j=\theta_j-\theta_{j-1}.
$$
Extend their sum by the identity on the complementary projection
to obtain a unitary $W\in\mathcal P_y$. The projections $q_j+q_{N+j}$
are mutually orthogonal and orthogonal to $q_1$. We have
$$
               \|W-1\|\le\max_j|t_j|=\pi/(2(m-1))<\eps .
$$
If $t_j\ne0$, then $j=s_{\ell}+1$ for some $1\le \ell<m$.
Both $T^jU$ and $T^{N+j}U$ are contained in $TV$.
Since $r$ is the identity on $C_c(V)$, both projections of
this pair are dominated by $uru^*$. This proves \eqref{eq:rotate}.

Take $v=Wu$. For $i<N-L$ we have $vz_i=z_{i+1}$, since $W$
fixes the range of $uz_i$. For $-L<j\le0$,
$$
 uz_{N+j-1}=Z_j\binom{\cos\theta_{j-1}}{\sin\theta_{j-1}},
 \qquad
 vz_{N+j-1}=Z_j\binom{\cos\theta_j}{\sin\theta_j}=z_{N+j}.
$$
The first equality at $j=1-L$ uses $\theta_{-L}=\pi/2$.
Also $vq=uq$, with final projection $q_1=e_{1,1}$.
Consequently $vev^*=e$ and \eqref{eq:cycle} holds. In particular
$pvp=pWu(1-q)p\in\mathcal P_y$. Take
$$
                   D'=C^*(D,W,pvp,z_1,\ldots,z_N).
$$
Lemma~\ref{lem:cuts} applies to $D'$, and \eqref{eq:commute}
gives \eqref{eq:retain}.
\end{proof}

\subsection{The increasing sequence of subalgebras}

\begin{proof}[Proof of Theorems~\ref{thm:ash} and~\ref{thm:C}]
Let $(b_n)$ be a sequence in $\mathcal P_y$ dense in $B_y$.
Starting with $D_1=\C1$ and $q^{(0)}=1$, apply
Lemma~\ref{lem:step} at stage $n$ with
$$
        D=D_n,\qquad r=q^{(n-1)},\qquad \eps=2^{-n}.
$$
Denote the resulting algebra by $D'_n$, the projections by
$p_n,q^{(n)}$, the matrix units by $(e^{(n)}_{i,k})_{i,k=1}^{N_n}$
and the unitary by $W_n$. Take
$$
 \begin{aligned}
 B_n&=p_nD'_np_n\oplus
              \spn\{e^{(n)}_{i,k}:1\le i,k\le N_n\},\\
 D_{n+1}&=C^*(D'_n,b_n).
 \end{aligned}
$$
The hypotheses of the lemma hold at the next stage. By
\eqref{eq:retain},
$$
                 D_n\subset B_n\subset D'_n\subset D_{n+1}.
$$
Thus, the $B_n$ increase with dense union in $B_y$, and
$W_n\in B_{n+1}$.

Set $f_n=uq^{(n)}u^*$. The projections $f_n$ decrease from
$f_0=1$. By \eqref{eq:rotate}, $W_n-1$ is supported on
$f_{n-1}-f_n$. These differences of projections are pairwise
orthogonal. Then
$$
 \|W_n\cdots W_{\ell}-1\|=\Big\|\sum_{k=n}^{\ell}(W_k-1)\Big\|
             =\max_{n\le k\le \ell}\|W_k-1\|\le 2^{-n}.
$$
The products therefore converge in norm in $B_y$. Take
$$
 R_n=\lim_{\ell\to\infty}W_nW_{n+1}\cdots W_{\ell},
 \qquad V_n=R_nu .
$$
Then
\begin{equation}\label{eq:tail}
 \|R_n-1\|\le 2^{-n},\qquad
 R_{n+1}-1=f_n(R_{n+1}-1)f_n,\qquad V_n=W_nV_{n+1}.
\end{equation}
It follows that $A_n=C^*(B_n,V_n)$ is contained in $A_{n+1}$.
Since $V_n\to u$ and $C(X)\subset B_y$, the union of the
$A_n$ is dense in $A$.

Fix $n$ and omit the index $n$ on $p,q,N,e_{i,k}$. Set
$v=W_nu$. Since $W_nf_n=f_n$ and $f_nu=uq$, it follows
from \eqref{eq:tail} that $V_n(1-q)=v(1-q)$ and
$V_nq=V_{n+1}q$. So
\eqref{eq:cycle} becomes
$$
                 V_n=pvp+\sum_{i=1}^{N-1}e_{i+1,i}+V_{n+1}q .
$$
Since $R_{n+1}$ commutes with $f_n$, the last term has
initial projection $q=e_{N,N}$ and final projection $f_n=e_{1,1}$. Hence,
$a_n=e_{N,1}V_nq$ is a unitary in $qA_nq$ and
$V_{n+1}q=e_{1,N}a_n$. Since $pvp\in pD'_np$, the matrix
units identify $A_n=C^*(B_n,V_n)$ with
$$
                  pD'_np\ \oplus\ M_N(C^*(a_n)),
$$
where $q$ is the unit of $C^*(a_n)$. Indeed, the matrix
$(b_{ik})$ corresponds to $\sum_{i,k}e_{i,N}b_{ik}e_{N,k}$.
Here $C_n=pD'_np$ is subhomogeneous by Lemma~\ref{lem:cuts},
and $B_n$ corresponds to $C_n$ together with the constant
matrices in the second summand.

We show that $\sigma_{qA_nq}(a_n)=\mathbb T$ and
$A_n\cap B_y=B_n$. Denote $Q=\pi_y(q)$ and let $a$ be the
restriction of $\pi_y(a_n)$ to $Q\HH$. Recall that $Qe_0=e_0$.
In the expression
$$
              a_n=e_{N,1}R_nu q
$$
all factors except $u$ belong to $B_y$, so their images
commute with $E$. Since $S=\pi_y(u)$ leaves $E\HH$
invariant and $Se_0=e_1$, the unitary $a$ leaves $EQ\HH$
invariant and sends $e_0$ into $EQ\HH$. The adjoint $a^*$ therefore leaves $(1-E)Q\HH$ invariant.
Consequently
$$
 a^j e_0\in
 \begin{cases}
   EQ\HH,&j>0,\\
   (1-E)Q\HH,&j\le0 .
 \end{cases}
$$
These vectors form an orthonormal family, since
$\langle a^i e_0,a^j e_0\rangle=\langle e_0,a^{j-i}e_0\rangle=0$
for $i<j$. On their closed span $a$ is the bilateral shift,
so $a_n$ has spectrum $\mathbb T$.

If $f\in C(\mathbb T)$ and $f(a_n)\in B_y$, then $f(a)$
commutes with $E|_{Q\HH}$. That is,
$$
      \widehat f(j)=\langle a^je_0,f(a)e_0\rangle=0
                                      \qquad(j>0).
$$
Applying the same argument to $\overline f$ gives the vanishing
of the negative Fourier coefficients. That is, $f$ is constant.
For $b\in A_n\cap B_y$ each entry $e_{N,i}be_{k,N}$ lies in
$C^*(a_n)\cap B_y=\C q$. This gives $A_n\cap B_y=B_n$,
proving Theorem~\ref{thm:ash}. In particular the increasing
union of the subhomogeneous algebras $A_n$ is dense in $A$,
which proves Theorem~\ref{thm:C}.
\end{proof}

\section{The proof of Theorem~\ref{thm:main}}\label{obstruction}

\subsection{The base system}

We use the construction of words of Lindenstrauss and Weiss
\cite{LW} and Giol and Kerr \cite{GK}. Take $Y=\PP$, with the
quotient metric from $S^2$, and give $Y^L$ the maximum metric.
At each stage all words agree on the prescribed positions.
The remaining positions are free and can be filled independently
with elements of $Y$.

\begin{definition}
Set $L_1=2$, $\mathcal W_1=Y^2$ and $J_1=\{0,1\}$. Suppose that
$\mathcal W_n\subset Y^{L_n}$ has been defined, with free positions
$J_n\subset[0,L_n)$. Choose a finite $2^{-n}$-net
$\mathcal V_n$ in $\mathcal W_n$. Form a word $v_n$ by concatenating
the words $ab$, one for each ordered pair
$(a,b)\in\mathcal V_n^2$, in a fixed order. Take
$$
 d_n=2|\mathcal V_n|^2,\qquad
 b_n=\min\{2^j:2^j>2^{n+3}d_n,\ j\in\N\},\qquad k_n=b_n-d_n .
$$
Then $v_n$ consists of $d_n$ words of length $L_n$.
Define
$$
 \begin{aligned}
 L_{n+1}&=b_nL_n,\\
 \mathcal W_{n+1}&=\{a_1\cdots a_{k_n}v_n:a_i\in \mathcal W_n\},\\
 J_{n+1}&=\bigsqcup_{i=0}^{k_n-1}(iL_n+J_n).
 \end{aligned}
$$
\end{definition}

The fraction of free positions satisfies
\begin{equation}\label{density}
 \frac{|J_n|}{L_n}=\prod_{i<n}\left(1-\frac{d_i}{b_i}\right)
 \ge 1-\sum_{i<n}\frac{d_i}{b_i}>\frac78 .
\end{equation}
Let $(\Omega,\tau)$ be the odometer associated to $(L_n)$.
For $t\in\Omega$, the intervals of order $n$ are
$$
 I_{j,n}(t)=[jL_n-t_n,(j+1)L_n-t_n),\qquad j\in\Z .
$$
Let $\sigma$ be the left shift on $Y^\Z$, and set
$$
 \begin{aligned}
 X_0&=\{(x,t)\in Y^\Z\times\Omega:
                 x|_{I_{j,n}(t)}\in \mathcal W_n\ \text{for all }j,n\},\\
 T_0(x,t)&=(\sigma x,t+1).
 \end{aligned}
$$
The conditions at each order are closed and imply those at every
smaller order. A periodic repetition of any member of $\mathcal W_n$
with $t=0$ satisfies the conditions through order $n$.
Then $X_0$ contains a point $(x^0,0)$ by compactness.
It is invariant under $\sigma\times\tau$ and its inverse.
The projection onto $\Omega$ is surjective by minimality of
$\tau$.

\begin{lemma}\label{base}
The system $(X_0,T_0)$ is minimal. For each $n$ there is
a continuous map $\iota_n\colon Y^{J_n}\to X_0$ such that,
if $\iota_n(y)=(x,t)$, then $t=0$, $x_j=y_j$ for
$j\in J_n$ and $x_j=x_j^0$ otherwise.
\end{lemma}
\begin{proof}
Let $(x,t),(x',t')\in X_0$. Fix a finite interval $I\subset\Z$,
$\eps>0$ and $k\ge1$. Choose $n\ge k$ with
$L_n\ge |I|$ and $2^{-n}<\eps$. The interval $I$ is contained
in two consecutive intervals of order $n$ for $t'$, starting
at $s'$, say. By the choice of the finite net, each interval of
order $n+1$ for $t$ contains a pair starting at some $s$ with
$$
   \max_{0\le j<2L_n} d_Y(x_{s+j},x'_{s'+j})<\eps .
$$
Since $s\equiv-t_n$ and $s'\equiv-t_n'\pmod{L_n}$, we have
$$
     t_i+s-s'\equiv t'_i\pmod {L_i}\qquad (1\le i\le k).
$$
Then $T_0^{s-s'}(x,t)$ belongs to the specified neighborhood of
$(x',t')$, proving minimality.

The interval $[0,L_n)$ lies in the first constituent word
at each higher order. Since $k_i\ge1$, replacing the entries of
$x^0$ in $J_n$ by $y$ preserves all the defining conditions
of $X_0$. This gives $\iota_n$.
\end{proof}

\subsection{The two projections}

By Lemma~\ref{base}, Proposition~\ref{thm:extension} applies to
$(X_0,T_0)$. Let
$\rho\colon X\to X_0$ be the resulting factor map and
$s_0\colon X_0\to X$ its continuous section. Write $A=A(X,T)$.

Let $\beta$ be the projection over $\PP$ defined before
Lemma~\ref{lem:bundle}. For $z\in X$ with $\rho(z)=(x,t)$ define
$h\in C(X)$ and $q\in M_2(C(X))$ by
$$
                 h(z)=1_{\{t_1=0\}},\qquad q(z)=\beta(x_0).
$$
Since $L_1=2$, $uhu^*=1-h$. The trivialization of
$\lambda\oplus\lambda$ gives the second of the equivalences
$$
                 h^{\oplus2}\sim1_A,\qquad q^{\oplus2}\sim1_2.
$$

\Needspace{5\baselineskip}
\begin{lemma}\label{obs}
In $A$ we have $h\not\precsim q$.
\end{lemma}
\begin{proof}
Suppose that $w\in M_{2,1}(A)$ satisfies $w^*w=h$ and $qw=w$.
As in \cite[proof of Theorem~3.3]{HP}, choose a column $v$
of Laurent polynomials of width at most $R$ with
$\|v-w\|<1/2$. Then
$$
 \|\pi_z(qv)\eta\|\ge\tfrac12\|\eta\|
            \qquad(z\in X,\ \eta\in\ran\pi_z(h)).
$$
Choose $L=L_n>4R$. For $y\in Y^{J_n}$, set
$z=s_0(\iota_n(y))$ and write $\iota_n(y)=(x,0)$.
Since $\rho(T^jz)=(\sigma^jx,j)$, we have
$$
 h(T^jz)=1_{\{j\ \mathrm{even}\}},\qquad q(T^jz)=\beta(x_j).
$$
On the interval $[R,L-R)$ the range of $\pi_z(h)$ is the
fixed subspace spanned by the even coordinates, of dimension
$L/2-R$. By the width bound, $\pi_z(qv)$ maps this space
into the range of
$$
                \diag\big(\beta(x_0),\ldots,\beta(x_{L-1})\big).
$$
The entries of this compression depend continuously on $y$.
The lower bound therefore gives a bundle embedding over $Y^{J_n}$
$$
 \one^{L/2-R}\lhook\joinrel\longrightarrow
 \left(\bigoplus_{j\in J_n}\lambda_j\right)\oplus\one^{L-|J_n|}.
$$
Lemma~\ref{lem:bundle} and \eqref{density} give
$L/2-R\le L-|J_n|<L/8$, contrary to $L>4R$.
\end{proof}

\begin{proof}[Proof of Theorem~\ref{thm:main}]
Let $(X,T)$ be the extension of $(X_0,T_0)$ constructed above.
The crossed product $A=C(X)\rtimes_T\Z$ is separable and unital.
It is simple by minimality and freeness \cite[Corollary to
Theorem~1]{AS}. An invariant probability measure gives a tracial
state, faithful by simplicity. Thus, $A$ is stably finite.
By Proposition~\ref{thm:extension}, $A$ has real rank zero, and
by Theorem~\ref{thm:C} it is ASH, hence nuclear. By Alboiu and
Lutley \cite[Corollary~3.36]{AL}, $A$ has stable rank one.

By Lemma~\ref{obs} and \eqref{eq:cancel}, the class
$x=[q]-[h]$ is not positive. Since $q^{\oplus2}\sim1_2$
and $h^{\oplus2}\sim1_A$, we have
$$
                 x\notin K_0(A)^+,\qquad 2x=[1_A]>0 .
$$
Hence, $K_0(A)$ is not weakly unperforated.
\end{proof}

\section{Comparison in an odometer crossed product}\label{sec:crossed}

\subsection{A comparison criterion}

In the construction of Theorem~\ref{main}, a projection $g$
becomes properly infinite in a crossed product, while a nonzero
subprojection $e$ remains finite. The following form of
R\o rdam's criterion \cite[Lemma~6.4]{Ror} involves only the
nonpositive translates of $e$.

Let $(\Omega,\tau)$ be the odometer of Definition~\ref{odometer}
with $L_n=2^n$. Given an automorphism $\alpha$ of a
$C^*$-algebra $J_0$, take
$$
 \widetilde\alpha(f)(t)=\alpha(f(t-1)),\qquad
             C=C(\Omega,J_0)\rtimes_{\widetilde\alpha}\Z .
$$
We identify $J_0$ with the constant functions.

\begin{proposition}\label{prop:criterion}
Let $J_0$ be a simple separable nuclear $C^*$-algebra of real
rank zero and stable rank one. Suppose that
$\alpha$ is an automorphism of $J_0$ and that $0\ne e\le g$
are projections in $J_0$ satisfying
\begin{gather}
 \alpha(g)\le g,\qquad
 \alpha(g)^{\oplus2}\precsim g\precsim e^{\oplus2},\label{two}\\
 g\not\precsim\bigoplus_{j=0}^n\alpha^{-j}(e)
                           \qquad(n\ge0).\label{eq:orbit}
\end{gather}
Then $B=gCg$ is a simple, separable, unital, nuclear
$C^*$-algebra of real rank zero. In $B$ the projection $e$
is finite and both $g$ and $e\oplus e$ are properly infinite.
\end{proposition}

\subsection{Real rank zero of the corner}\label{sub:odorr}

\begin{lemma}\label{odo}
Let $J_0$ be a nonzero simple separable $C^*$-algebra of real
rank zero and stable rank one and let $\alpha$ be an automorphism
of $J_0$. Then $C$ is simple and $pCp$ has real rank zero for
every nonzero projection $p\in J_0$. If $J_0$ is nuclear, so
is $C$.
\end{lemma}
\begin{proof}
The primitive ideal space of $C(\Omega,J_0)$ is $\Omega$.
The induced action is minimal and free. Then $C$ is simple
by \cite[Corollary to Theorem~1]{AS}. Nuclearity follows from
amenability of $\Z$ when $J_0$ is nuclear.

We use two partitions of the orbit into intervals of equal
length, with the second partition translated by half a period.
The two corresponding matrix algebras over $J_0$ have real
rank zero. We shall cut a self-adjoint element into two almost
reducing corners so that each compression can be approximated
in one of these matrix algebras.

\step{1} Let $y=y^*\in pCp$. If $0$ is not interior to its
spectrum in $pCp$, arbitrarily small scalar shifts suffice.
Otherwise take $a>0$ with $[-a,a]\subset\sigma(y)$ and take
$$
      b=\max\{|y|,ap\}^{1/2},\qquad x=b^{-1}yb^{-1}.
$$
Then $\sigma(x)=[-1,1]$. Since $y=bxb$, it suffices to
approximate $x$ by invertible self-adjoint elements.

Represent $J_0$ faithfully and nondegenerately on a Hilbert
space $H$ with a unitary $V$ implementing $\alpha$, by taking
the direct sum of the translates of a faithful representation.
The regular representation at $0\in\Omega$ on $\ell^2(\Z,H)$
is given by
$$
       (f\xi)(j)=\alpha^{-j}(f(j))\xi(j),\qquad
       (U\xi)(j)=\xi(j-1).
$$
Here $U\in\Mcal(C)$ implements $\widetilde\alpha$, and $\Z$ is identified
with its dense image in $\Omega$. Faithfulness follows from
simplicity. A Laurent polynomial $z=\sum_{|h|\le w} f_h U^h$
whose coefficients are constant on cosets of $M\Omega$, with
$M$ a power of two, satisfies
\begin{equation}\label{eq:period}
 z_{ij}=0\quad(|i-j|>w),\qquad
 z_{i+k,j+k}=\alpha^{-k}(z_{ij})\quad(k\in M\Z).
\end{equation}
Such polynomials are dense in $C$. Compression by $p$ and
symmetrization preserve this class, since the odometer partitions
are permuted by translation.

For a power of two $L$, let $e_L=1_{L\Omega}$ in the
multiplier algebra. As in Lemma~\ref{return}, the map
$$
  M_L(J_0)\longrightarrow C,\qquad
  (a_{ij})\longmapsto\sum_{0\le i,j<L} U^i(e_La_{ij})U^{-j}
$$
identifies $M_L(J_0)$ with the algebra $F_L$ of block diagonal
operators having block $\alpha^{-kL}((a_{ij}))$ on
$[kL,(k+1)L)$, $k\in\Z$. In particular $p\in F_L$, with first block
$\diag(\alpha^{-i}(p))_{0\le i<L}$.

\step{2} For an interval $I$ write $x_I,p_I$ for the
compressions to $I$. Their entries belong to $J_0$ by
polynomial approximation. Write $L=4l$, where $l\ge2$
is a power of two, and $I_j=[jl,(j+1)l)$
for $0\le j\le3$. For $I=I_1,I_3$, write
$$
 p_I=\diag(\alpha^{-j}(p))_{j\in I},\qquad
 G_I=p_I M_l(J_0)p_I .
$$
In $G_I$ let $d_I$ be the scalar diagonal multiplied by
$p_I$, increasing linearly from zero to one on $I_1$ and
decreasing from one to zero on $I_3$. Set $Z_I=d_I+\ii x_I$.
We prove, as $L\to\infty$, that
\begin{equation}\label{eq:normal}
 \|[Z_I,Z_I^*]\|\longrightarrow0,\qquad
 \sup_{\lambda\in\C}
 \dist(Z_I-\lambda p_I,\GL_0(G_I))\longrightarrow0 ,
\end{equation}
where $\GL_0$ denotes the identity component of the invertible
group. The first assertion follows by polynomial approximation.
Indeed, for $z=pzp$ as in \eqref{eq:period},
$$
         \|[d_I,z_I]\|\le (l-1)^{-1}\sum_{|h|\le w}|h|\|f_h\|.
$$

Each $G_I$ is simple and has real rank zero and stable rank one
by Remark~\ref{rem:ranks}. The following estimate permits us to
control the second term in \eqref{eq:normal} by testing vectors
in a faithful representation.

\smallskip
\noindent\emph{Claim.}
If $G$ is a simple unital $C^*$-algebra of real rank zero
and stable rank one, then
\begin{equation}\label{eq:component}
          \dist(v,\GL_0(G))\le\min\sigma(|v|)\qquad(v\in G).
\end{equation}

Indeed, let $c>\min\sigma(|v|)$ and choose a nonzero projection
$e$ in the hereditary subalgebra generated by $(c1_G-|v|)_+$.
Then $\|ve\|\le c$. We show that $v(1_G-e)$ belongs to the
closure of $\GL_0(G)$. Given an invertible $v'$ close to $v$,
choose a unitary $u\in eGe$ with $[1_G-e+u]=-[v']$
in $K_1(G)$. This is possible since $e$ is full and the
inclusion $eGe\subset G$ induces an isomorphism on $K_1$.
Both algebras have stable rank one, so the components of their
invertible groups are identified with $K_1$
by \cite[Theorem~2.10]{RiK}. In particular $v'(1_G-e+u)$
belongs to $\GL_0(G)$. The path
$$
              t\longmapsto v'(1_G-e+tu),\qquad 0<t\le1 ,
$$
consists of invertibles. Taking $t\downarrow0$ and then
$v'\to v$ proves the assertion about $v(1_G-e)$.
So $\dist(v,\GL_0(G))\le\|ve\|\le c$, proving the claim.

\smallskip
For $\lambda$ outside $[0,1]+\ii[-1,1]$, a scalar rotation
of $Z_I-\lambda p_I$ has strictly positive real part, so this
element belongs to $\GL_0(G_I)$. Inside the rectangle write
$\lambda=s+\ii t$. Given $\eta>0$, fix $z=pzp=z^*$
as in \eqref{eq:period} with $\|x-z\|<\eta$.
Choose a finite $\eta$-net $\{t_i\}$ of $[-1,1]$ and
finitely supported unit vectors $\xi_i$ in the range of $p$
with $\|(x-t_ip)\xi_i\|<\eta$. The unitaries
$$
                   (T_k\xi)(j)=V^{-k}\xi(j-k)
                    \quad(k\in M\Z)
$$
commute with $p$ and $z$ by \eqref{eq:period}.
Choose $i$ with $|t-t_i|<\eta$. For all sufficiently large
$l$, uniformly in $s$, the sites where the scalar diagonal
differs from $s$ by less than $\eta$ contain an interval
longer than $M$ plus the largest diameter of the supports.
Translate $\xi_i$ into that interval by some $T_k$.
For $\zeta=T_k\xi_i$ we have
$$
 \|(x-tp)\zeta\|\le 2\|x-z\|+\|(x-t_ip)\xi_i\|+|t-t_i|<4\eta,
 \qquad \|(Z_I-\lambda p_I)\zeta\|<5\eta .
$$
Since the representation of $G_I$ on the range of $p_I$
is faithful, $\min\sigma(|Z_I-\lambda p_I|)\le5\eta$ throughout
the rectangle, for both intervals and all sufficiently large $l$.
Applying \eqref{eq:component} in $G_I$ and letting
$\eta\downarrow0$ proves the second assertion of \eqref{eq:normal}.

\step{3} By Kachkovskiy and Safarov \cite[Theorem~1.1]{KS},
the distance from $Z_I$ to the normal elements of finite
spectrum in $G_I$ is bounded by an absolute constant times the
sum of $\|[Z_I,Z_I^*]\|^{1/2}$ and the supremum in
\eqref{eq:normal}. Taking real and imaginary parts gives commuting
self-adjoint elements $d'_I,x'_I$ of finite spectrum with
$\|d'_I-d_I\|+\|x'_I-x_I\|\to0$. Let
$r_I=1_{[1/2,\infty)}(d'_I)$. Denote by $b_0,b_1$ the
restrictions of $p_I$ to the $w$ sites nearest the endpoints
where the scalar diagonal is zero and one, respectively. Then
\begin{equation}\label{eq:ramp}
 \begin{split}
 \|[r_I,x_I]\|&\le2\|x_I-x'_I\|,\\
 \|r_I b_0\|&\le2\|d'_I b_0\|,\qquad
 \|(p_I-r_I)b_1\|\le2\|(p_I-d'_I)b_1\|.
 \end{split}
\end{equation}
The last two inequalities follow from $r_I\le 4(d'_I)^2$ and
$p_I-r_I\le 4(p_I-d'_I)^2$. All three bounds tend to zero
for fixed $w$, since the variation of the scalar diagonal on
the first or last $w$ sites is at most $w/(l-1)$.

\step{4} Define complementary projections $r$ and $s_0=p-r$
in $pF_Lp$ by their blocks in the first period as indicated
below. The graph gives the scalar diagonal, extended by zero
on $I_0$ and by one on $I_2$.
$$
\begin{tikzpicture}[paper,x=2.47cm,y=.52cm]
 \foreach \j/\a in {0/0,1/l,2/{2l},3/{3l},4/{4l}}{
   \draw[thin,black!38] (\j,-2.8)--(\j,1.75);
   \node[below] at (\j,-2.8) {$\a$};
 }
 \foreach \j in {0,1,2,3} \node at (\j+.5,2.04) {$I_{\j}$};
 \draw[thin,black!38] (0,0)--(4,0);
 \draw[semithick] (0,0)--(1,0)--(2,1.34)--(3,1.34)--(4,0);
 \node[left] at (-.03,1.34) {$1$};
 \node[left] at (-.03,0) {$0$};
 \node[left] at (-.03,-.99) {$r$};
 \node[left] at (-.03,-2.15) {$s_0$};
 \foreach \j/\a/\b in {.5/0/{p_{I_0}},1.5/{r_{I_1}}/{p_{I_1}-r_{I_1}},2.5/{p_{I_2}}/0,3.5/{r_{I_3}}/{p_{I_3}-r_{I_3}}}{
   \node at (\j,-.99) {$\a$};
   \node at (\j,-2.15) {$\b$};
 }
 \draw[line width=1pt] (0,-1.55)--(0,-.4) (4,-1.55)--(4,-.4)
                        (2,-2.72)--(2,-1.58);
\end{tikzpicture}
$$
The heavy strokes indicate the cuts for the two partitions.
At each cut the projection in the corresponding row vanishes
throughout the interval immediately to its right.

Keep $\eta,z,M,w$ fixed and take $l>w$ with $M\mid L$.
On the first four intervals the diagonal blocks of $[r,z]$
have norm at most $2\eta+o(1)$, since $\|z_I-x_I\|<\eta$.
By \eqref{eq:period} the same bound holds in every period.
Each off-diagonal block of $z$ joins two adjacent intervals
and is supported on the $w$ sites nearest the common endpoint.
On one side $r$ equals zero or the corresponding restriction of
$p$. On the other side \eqref{eq:ramp} applies to $b_0$
or $b_1$, respectively. This includes the boundary between periods, by
\eqref{eq:period}. The blocks for each boundary and direction
form a direct sum over all periods. That is,
$\|[r,z]\|\le2\eta+o(1)$.

Since $r$ vanishes on $I_0$ in every period and $w<l$,
$rzr$ has no entries joining distinct periods. Thus,
$rzr\in rF_Lr$ by \eqref{eq:period}. For the partition starting
at $2l$, the projection $s_0$ is block diagonal and vanishes
on the first $l$ sites of each block. The same argument, with
$F'_L=U^{2l}F_LU^{-2l}$, gives $s_0\in F'_L$ and
$s_0zs_0\in s_0F'_Ls_0$. Both corners have real rank zero.
Their units sum to $p$, and
$$
      \|x-rzr-s_0zs_0\|\le\|x-z\|+\|[r,z]\|\le3\eta+o(1).
$$
Approximating in their direct sum and letting $\eta\downarrow0$
proves the lemma.
\end{proof}

\subsection{Finiteness of the projection}

\begin{proof}[Proof of Proposition~\ref{prop:criterion}]
By Lemma~\ref{odo}, $B$ is simple, separable, unital and nuclear,
and $\RR(B)=0$.

Let $U$ be the unitary in the multiplier algebra $\Mcal(C)$
implementing $\widetilde\alpha$.
Since $\alpha(g)\le g$, the partial isometry $Ug$ belongs
to $B$ and implements $g\sim\alpha(g)$. By \eqref{two},
$$
         g^{\oplus2}\precsim g\precsim e^{\oplus2},
 \qquad  e^{\oplus4}\precsim g^{\oplus2}\precsim e^{\oplus2}.
$$
Hence, $g$ and $e^{\oplus2}$ are properly infinite.

Suppose $e$ were infinite. By simplicity and Remark~\ref{full}
it would be properly infinite, whence $g\precsim e$ in $C$.
As in \cite[Lemma~6.4]{Ror}, choose a Laurent polynomial $z=ezg$
of width $N$ with $\|z^*z-g\|<1/2$. In the representation of
Lemma~\ref{odo} its column at zero satisfies
$$
  Z=(z_{j0})_{j=-N}^N,\qquad
  Z=\diag(\alpha^{-j}(e))_{j=-N}^N Zg,\qquad
  \|Z^*Z-g\|<1/2 .
$$
The polar part of $Z$ over $J_0$ gives
$g\precsim\bigoplus_{j=-N}^N\alpha^{-j}(e)$. Applying
$\alpha^{-N}$ and using $g\le\alpha^{-N}(g)$ contradicts
\eqref{eq:orbit}.
\end{proof}

\section{The coefficient algebra and its endomorphism}\label{sec:ordered}

To obtain \eqref{eq:orbit} we need a comparison which fails
for sums of arbitrarily many translates. We first construct
an endomorphism which moves the matrix positions while leaving
the bundle coordinates fixed. Distinct iterates then use
disjoint sets of coordinates. We also reserve a projection $w$
for the homomorphism which will make the inductive limit simple.

\subsection{Ordered matrices}\label{sub:matrices}

Take $Y=\PP$, $X=Y^\N$ and let $x_j$ be the coordinate
maps on $X$. All matrices in this section are over $C(X)$.
We require a bound on the number of columns through which
the part of a matrix crossing a cut factors. The factors must
be continuous on $X$. For example, the projection $\beta(x_1)$ has rank one
at each point, but a factorization through one column would
give a nowhere vanishing section of $\lambda$ by restriction
to the first coordinate. For the ideal we impose the same condition on the whole matrix.
In a bundle comparison an error in this ideal costs at most a
fixed number of trivial summands, independently of matrix size.

For a family $\mathbf N=(N_s)_{s\in S}$ of positive integers
write
$$
             \B(\mathbf N)=\prod_{s\in S}M_{N_s}(C(X)).
$$
In a matrix of size $N=N_s$ denote by $E_i$ the projection
onto the first $i$ positions and set $F_i=1-E_i$,
$0\le i\le N$. We call $(E_i,F_i)$ a \emph{cut}.
For a rectangular matrix $Z$ write $Z\in\FF_h$ if
$Z=AB$, where $A$ has $h$ columns and $B$ has $h$
rows, both over $C(X)$. Let $\Ord_0(\mathbf N)$ consist of
the families $T\in\B(\mathbf N)$ for which some $h$ satisfies
\begin{equation}\label{eq:cutbound}
 E_iT_sF_i,\ F_iT_sE_i\in\FF_h
           \qquad(s\in S,\ 0\le i\le N_s).
\end{equation}
We call $h$ a \emph{cut bound} for $T$. For instance,
matrices of bandwidth $h$ have cut bound $h$.
Inserting $E_i+F_i=1$ in a product shows that
$\Ord_0(\mathbf N)$ is a unital $*$-algebra. Set
$$
 \begin{aligned}
 \Ord(\mathbf N)&=\overline{\Ord_0(\mathbf N)},\\
 \J(\mathbf N)&=\overline{\{T\in\B(\mathbf N):
                 \text{ for some }h,\ T_s\in\FF_h\text{ for all }s\}} .
 \end{aligned}
$$
We call $\Ord(\mathbf N)$ the algebra of ordered matrices.
The ideal $\J(\mathbf N)$ of $\B(\mathbf N)$ is contained in
$\Ord(\mathbf N)$ and contains all finitely supported families.

For our construction take $S=\N_0$ and
$$
          m_s=3^s,\qquad N_s=2m_s,\qquad
          \D=\Ord/\J ,
$$
where we suppress $\mathbf N$ from the notation.
Since $N_s\to\infty$, every family factoring through a fixed
number of columns has distance at least one from the unit.
In particular $\D\ne0$.

\begin{proposition}\label{matrix}
The quotient $\D$ is nuclear and has real rank zero and stable rank one.
\end{proposition}

We first give the construction in $\D$ and use
Proposition~\ref{matrix} to pass to a separable invariant
subalgebra. We prove nuclearity in Section~\ref{sec:subdivision}
and the two rank assertions in Section~\ref{sec:ranks}.

\subsection{An endomorphism and two projections}\label{sub:coeff}

\begin{proposition}\label{coeff}
There is a separable unital nuclear subalgebra $D\subset\D$
of real rank zero and stable rank one with no nonzero
finite-dimensional representations. There are
an injective endomorphism $\theta$ of $D$, a projection
$q_0$ and mutually orthogonal projections $f_1,f_2,w$ in $D$
such that
$$
  q_0\sim1_D-q_0,\qquad
  f_1=\theta(1_D)\sim f_2,\qquad w\ \text{is full},
$$
and for all $n\ge0$,
\begin{equation}\label{ob}
       \theta^n(1_D)\not\precsim
       \bigoplus_{j=0}^n\big(\theta^j(q_0)\oplus\theta^j(w)\big).
\end{equation}
\end{proposition}
\begin{proof}
Identify $M_{N_s}$ with $M_{m_s}\otimes M_2$, in this
order. For $s\ge1$ let $V_s\colon\C^{N_{s-1}}\to\C^{N_s}$
be the isometry which sends pair $i$ to pair $3i-2$,
preserving the order within each pair. Define
$$
 \Theta(T)_0=0,\qquad \Theta(T)_s=V_s T_{s-1}V_s^* .
$$
Equivalently, on the matrix units of $M_{m_{s-1}}$ the map is
$$
 e_{ij}\otimes b\longmapsto e_{ij}\otimes e_{11}\otimes b
   \quad\text{in }M_{m_{s-1}}\otimes M_3\otimes M_2(C(X)).
$$
Since $V_s$ preserves the order of the selected positions,
$E_i V_s=V_s E_j$ for the number $j$ of selected positions
among the first $i$. Thus, \eqref{eq:cutbound} shows that
$\Theta$ preserves $\Ord_0$ and $\J$ and induces
an endomorphism $\theta$ of $\D$. It is injective, since
$V_s^*\Theta(T)_s V_s=T_{s-1}$ and compression preserves the
number of columns in a factorization.

We use the same notation for a family in $\Ord$ and its
image in $\D$. For $1\le j\le3$ let $f_j$ select pair $j$ in each group
of three pairs, with value zero at $s=0$. The family supported
at $s=0$ belongs to $\J$. Matrix units in blocks of size six
give
$$
       \theta(1_{\D})=f_1,\qquad
       f_1+f_2+f_3=1_{\D},\qquad f_1\sim f_2\sim f_3 .
$$
At level $s\ge1$ use the coordinates in $(N_{s-1},N_s]$
in groups of four. There are $m_{s-1}$ such groups. For
$1\le i\le m_{s-1}$, set $d=N_{s-1}+4(i-1)$ and define
$q_0,w$ by the following diagonal blocks of size two, using
the projection $\beta$ preceding Lemma~\ref{lem:bundle}.
$$
\begin{array}{c|ccc}
 \text{pair}&3i-2&3i-1&3i\\ \hline
 q_0&\beta(x_{d+1})&\beta(x_{d+2})&\beta(x_{d+3})\\
 w&0&0&\beta(x_{d+4})
\end{array}
$$
At $s=0$ take $q_0=\beta(x_1)$ and $w=0$.
The partial isometry
$U(v)^*e_{2,1}U(v)$ depends only on $\R v$ and implements
$\beta\sim 1_2-\beta$. Applying it in each pair gives
$$
       q_0\sim1_{\D}-q_0,\qquad w\sim f_3-w .
$$
The implementing matrices have uniformly bounded bandwidth.
In particular,
$$
        w^{\oplus2}\sim f_3,\qquad
        w^{\oplus6}\sim f_3^{\oplus3}\sim1_{\D}.
$$
These equivalences will also give fullness of $w$ in the
separable algebra below.

Fix $n\ge0$ and $s>n$. The shift $\Theta$ moves matrix
positions and leaves the coordinate functions unchanged. Thus,
at level $s$ the left side of \eqref{ob} is a trivial bundle
of rank $a_s=N_{s-n}$, and the right side contains exactly
one line bundle from each coordinate in
$$
        \bigsqcup_{j=0}^n(N_{s-j-1},N_{s-j}]
                    =(N_{s-n-1},N_s].
$$
Write $r_s=N_s-N_{s-n-1}$.

Let $P_s$ and $R_s$ be the projections representing the two sides
of \eqref{ob} at coordinate $s$. If the comparison held, we could
lift the entries of a partial isometry implementing it to $\Ord$.
Multiplying the resulting column on the left by $(R_s)_s$ and on
the right by $(P_s)_s$ gives a column $Z$ with
$(P_s-Z_s^*Z_s)_s\in\J$. Then there is a fixed $k$ and there are
matrices $A_s,B_s$ over $C(X)$, with $B_s$ having $k$ rows, such that
$$
             \|P_s-Z_s^*Z_s-A_sB_s\|<1/2\qquad(s\ge0).
$$
On the range of $P_s$ the column $\binom{Z_s}{B_s}$ is pointwise
injective, since a unit vector in its kernel would contradict this
estimate. Fixing all unused coordinates, we obtain an embedding
$$
 \one^{a_s}\lhook\joinrel\longrightarrow
    \left(\bigoplus_{\nu=1}^{r_s}\lambda_\nu\right)\oplus\one^k
       \quad\text{over }Y^{r_s}.
$$
Lemma~\ref{lem:bundle} gives $a_s\le k$, contrary to
$a_s=2\cdot3^{s-n}\to\infty$ for fixed $n$. This proves
\eqref{ob} in $\D$.

To obtain the separable algebra we include the witnesses to
the equivalences as well as the projections. Let $D_1$ be
generated by $1_{\D},q_0,w,f_1,f_2,f_3$, the entries of the
partial isometries giving the equivalences above, and all their
forward iterates under $\theta$.

Suppose that $D_i$ is a separable unital subalgebra invariant
under $\theta$. Fix countable dense subsets of $D_i$ and of
$(D_i)_{\sa}$. By Proposition~\ref{matrix}, for each $k\ge1$
we can approximate the elements of the first set within $1/k$
by invertibles in $\D$, and those of the second by self-adjoint
invertibles. For each finite subset of the first set choose
completely positive contractions
$$
         \D\xrightarrow{\varphi} M_r\xrightarrow{\chi}\D
$$
such that $\|\chi\varphi(x)-x\|<1/k$ on that subset. Adjoin
to $D_i$ the chosen invertibles, the ranges of the maps $\chi$
and all their forward iterates under $\theta$. There are only countably many choices of $k$ and finite
subsets of a countable set. Each range $\chi(M_r)$ is
finite-dimensional. So the resulting invariant algebra
$D_{i+1}$ is separable.

Set $D=\overline{\bigcup_i D_i}$. Then $\theta(D)\subset D$,
and spectral permanence gives $\sr(D)=1$ and $\RR(D)=0$.
Restricting the maps $\varphi$ to $D$ gives completely positive
approximations of the identity of $D$, so $D$ is nuclear.
The relation $w^{\oplus6}\sim1_D$ gives fullness in $D$.
The equivalences among the $f_i$ give $1_D\sim\theta(1_D)^{\oplus3}$ and hence
$1_D\sim\theta^k(1_D)^{\oplus3^k}$ for every $k$. The rank
of the image of $1_D$ under any finite-dimensional
representation is therefore divisible by every $3^k$, so is
zero. Finally \eqref{ob} holds in $D$ since it holds in $\D$.
\end{proof}

\section{Subdivision and nuclear approximation}\label{sec:subdivision}

We shall use the same subdivision for nuclearity and stable
rank one. We choose consecutive intervals so that the interaction
across a whole interval is small. On each interval of length
greater than one, a lower bound for the same interaction allows
us to reduce the rank at every interior cut.

\subsection{Two estimates for triangular matrices}\label{sub:cuts}

Throughout Sections~\ref{sec:subdivision} and~\ref{sec:ranks}
we use the notation of Subsection~\ref{sub:matrices} for
$\Ord(\mathbf N)$ and $\J(\mathbf N)$ with any indexed
family $\mathbf N$ of lengths. We write $N=N_s$ at a fixed
coordinate and $E=E_i,\ F=1-E$ at a fixed cut.
For a bounded family factoring through $h$ columns the
two factors can be taken uniformly bounded. Indeed, in
\begin{equation}\label{normfac}
   Z=XY=X(X^*X+\eta)^{-1/2}\cdot (X^*X+\eta)^{1/2}Y
\end{equation}
the first factor is contractive and the squared norm of the
second is at most $\|Z\|^2+\eta\|Y\|^2$. Choose $\eta>0$
separately at each coordinate.

For $T_1,\ldots,T_m\in\Ord_0$ write
$\mathcal T=[T_1,\ldots,T_m,T_1^*,\ldots,T_m^*]$, $d=2m$.
The superscript $[d]$ denotes diagonal repetition on the $d$ summands of the domain.
The \emph{joint rank at the cuts} of this list is
\begin{equation}\label{joint}
       r=\sup_{s,x,E}\rank\big(E\mathcal T_s(x)F^{[d]}\big).
\end{equation}
It is finite and vanishes precisely when all the matrices are
diagonal. We induct on $r$ both here and in Subsection~\ref{sub:stable}.
Reducing $r$ may increase the number of columns in a continuous
factorization.

\begin{lemma}\label{triang}
If a bounded family $Z$ factors through a fixed number of columns, the
family of its strictly upper triangular parts $Z^{\up}$ belongs to $\J$.
\end{lemma}
\begin{proof}
By \eqref{normfac} it suffices to treat $Z=xy^*$ with continuous
columns of uniformly bounded norms. At each point, take
$a_j=|x_j|^2+|y_j|^2$ and $t_j=\sum_{h<j}a_h+a_j/2$.
The $t_j$ are nondecreasing in a fixed bounded interval.
For $\eta>0$ take a continuous function $g$ with values in $[0,1]$,
zero on $(-\infty,0]$ and one on $[\eta,\infty)$.
Use the entries $x_i\overline y_j g(t_j-t_i)$. The squared
Hilbert--Schmidt error from the strict upper triangle is bounded by
$2\eta\|x\|^2$, since $\sum_{j>i,\ t_j-t_i<\eta}|y_j|^2\le 2\eta$.
A uniform polynomial approximation of $g$ on the fixed difference
interval increases the Hilbert--Schmidt error by at most the uniform
error times $\|x\|\,\|y\|$. Expanding each monomial of $t_j-t_i$
gives a fixed number of outer products of continuous columns.
\end{proof}

\begin{lemma}\label{tracecut}
For a strictly upper triangular block matrix $T$ on a finite ordered
sum of finite-dimensional Hilbert spaces,
$$
             \|T\|\le  2\pi\sup_E\|ET(1-E)\|_1 ,
$$
where the cuts are between blocks and $\|\cdot\|_1$ is the trace norm.
\end{lemma}
\begin{proof}
For unit vectors $x=(x_j)$ and $y=(y_i)$ divide $[0,2]$ into
consecutive intervals $J_i$ of lengths $a_i=\|x_i\|^2+\|y_i\|^2$,
with midpoints $t_i$. Omit terms involving zero lengths. Then
$$
  \langle y,Tx\rangle
   =\int_0^2 \sum_{t_i<t<t_j}
           \frac{\langle y_i,T_{ij}x_j\rangle}{t_j-t_i}\,dt .
$$
For almost every $t$ each nonempty sum pairs a cut rectangle
with $(x_jy_i^*/(t_j-t_i))_{j,i}$. Let $c$ be the common
endpoint of the two intervals adjacent to this cut and take
$s_i=|t_i-c|$. The matrix of block norms is dominated by
$$
                \left(\frac{\sqrt{a_i a_j}}{s_i+s_j}\right)_{j,i}.
$$
The Schur test with weights $\sqrt{a_i/s_i}$ gives norm at
most $\pi$. Indeed, for each $i$ on the left,
$$
 \sum_{t_j>c}\frac{a_j}{(s_i+s_j)\sqrt{s_j}}
 \le\int_0^\infty\frac{du}{(s_i+u)\sqrt u}
 =\frac{\pi}{\sqrt{s_i}}
$$
by the midpoint inequality for the convex integrand on the
translated intervals $J_j-c$. The other estimate follows by
reflection. Trace duality and integration give the assertion.
\end{proof}

\subsection{Subdivision into consecutive blocks}\label{sub:subdivision}

For a subdivision into consecutive blocks let $\Blk$ be the norm
closure of the bounded families $C$ satisfying, for fixed $m,h$,
$$
          C_{ij}=0\quad(|i-j|>m),\qquad C_{ij}\in\FF_h .
$$
It is a $C^*$-algebra preserved on both sides by bounded block
diagonal families. It lies in the ordered algebra, since only
boundedly many block pairs cross any cut, including a cut inside
a block.

Replace each order of length $N$ by $N$ consecutive blocks
of length $N$. We use primes for the enlarged orders and the
subscript $b$ for the individual blocks. Thus,
$$
 \mathbf N'=(N_s^2)_{s\in S},\qquad
 \mathbf N_b=(N_s)_{(s,i),\,s\in S,\,1\le i\le N_s},\qquad
 \Ord'=\Ord(\mathbf N'),\quad \Ord_b=\Ord(\mathbf N_b),
$$
and similarly for $\B$ and $\J$. Writing $\Diag$ for
assembly into a block diagonal family, we have
$\Diag(\Ord_b)\subset\Ord'$ and $\Diag(\J_b)\subset\Blk$.

Choose continuous endpoints $0=c_0\le c_1\le\cdots\le c_N=N$.
All intervals have length at least one up to a possible last shorter
interval, followed only by empty intervals. For $[a,b]\subset[0,N]$
write $w[a,b]$ for the nonnegative diagonal whose $j$-th entry squared
is the length of $[j-1,j]\cap[a,b]$. Set
$$
 w_i=w[c_{i-1},c_i],\quad W=(w_1,\ldots,w_N)^{\mathrm t},\qquad
 U_a=w[0,a],\quad V_b=w[b,N] .
$$
Since $\sum_i w_i^2=1$, the column $W$ is an isometry.
A nonintegral endpoint $c_i=k+t$, $0<t<1$, splits just
one position between adjacent blocks. The weights at position
$k+1$ are $\sqrt t$ and $\sqrt{1-t}$, respectively.
This permits the subdivision to vary continuously over $X$.

\begin{lemma}\label{compress}
We have $WW^*\in\Ord'_0$, and compression by $W$ sends $\Ord'$ into
$\Ord$ and $\J'$ into $\J$. The same assertions hold for $W\oplus1_k$
when $k$ fixed positions are appended to both orders.
In particular $W^*\Ord'_0 W\subseteq\Ord_0$.
\end{lemma}
\begin{proof}
The diagonal blocks of $WW^*$ are diagonal. Off the block diagonal
only $w_iw_{i+1}$ and their adjoints can occur. Each such product
has at most one nonzero entry at each point and factors through one
column by taking the square roots of its diagonal entries.

For $Z\in\Ord'_0$ of cut bound $h$, fix an original cut after $1\le j<N$.
Cover $X$ by the open sets indexed by $i$ on which
$$
             c_{i-1}<j+1/4,\qquad c_i>j-1/4 .
$$
Sets of the same parity are disjoint, since an intervening interval
would have length less than $1/2$, and a final empty interval cannot
meet the two inequalities. Let $P_i$ be the enlarged cut after position
$j$ of block $i$. On the indicated set,
$P_i W E_{j-1}=WE_{j-1}$ and $(1-P_i)WF_{j+1}=WF_{j+1}$.
In the rectangle from $F_{j+1}$ to $E_{j-1}$ insert $P_iZ(1-P_i)$.
Multiply each of its two factors, after compression, by the square root
of the corresponding partition of unity function. Sum the first and
second factors separately for each parity. Mixed terms vanish. Restoring row $j$ and column $j+1$
costs at most two more columns. This gives
$$
 E_{j-1}W^*ZW F_{j+1}\in\FF_{2h},\qquad
 E_jW^*ZW F_j\in\FF_{2h+2}.
$$
Apply the same argument to $Z^*$.
Compression preserves the global column bound directly.
Norm closure and the possible extra $k$ rows and columns give the
assertions.
\end{proof}

\begin{proposition}\label{reduce}
Let $T_1,\ldots,T_m\in\Ord_0$ have joint rank $r>0$
as in \eqref{joint}. For every $\eps>0$ there are endpoints as above and
tridiagonal block families $Y_j$ in the enlarged order such that
\begin{equation}\label{reduceeq}
     \|Y_j-WT_jW^*\|<\eps,\qquad
        Y_j-\Diag(B_j)\in\Blk,\quad B_j\in(\Ord_b)_0 ,
\end{equation}
and the joint rank of $(B_j)_{j=1}^m$ is at most $r-1$.
Here $Y_j\in\Ord'_0$.
\end{proposition}
\begin{proof}
\step{1} Let $h$ be a common cut bound, $h_0=2(h+2)$ and
$\delta=\eps/(128h_0)$. Starting at $a=c_{i-1}$, take $b=c_i$
pointwise to be the least $b\in[\min(a+1,N),N]$ with
$$
      H(a,b):=\|U_a\mathcal T V_b^{[d]}\|\le\delta(1+b/N).
$$
The left side is nonincreasing in $b$, since $V_b$ decreases
by diagonal contractions. The right side is strictly increasing.
Then $b$ varies continuously. Indeed, every limit of selected
points satisfies the inequality and is either the lower endpoint
or a point of equality, which characterizes the selection.
We have $c_N=N$ and
\begin{equation}\label{eq:endpoints}
 H(a,b)\le2\delta,\qquad b-a>1\ \Longrightarrow\ H(a,b)\ge\delta .
\end{equation}

For each entry $T$ of $\mathcal T$ and $a\le b$ we have
$U_aTV_b\in\FF_{h_0}$. Use the piecewise linear hat functions
at the integers $k$ as a partition of unity in $a$.
Where $|a-k|<1$, the rows have indices at most $k+1$
and the columns have indices at least $k$. The cut before
$k$ and at most two extra rows suffice. Combine the factors
by parity as in Lemma~\ref{compress}, truncating at the ends.
This also applies to $w_iTw_{i+1}$ at the common endpoint.

\step{2} Retain the three central block diagonals of $WT_jW^*$
to obtain $Y_j$. The off-diagonal blocks belong to $\FF_{h_0}$
and the diagonal blocks have cut bound $h$. Hence,
$Y_j\in\Ord'_0$ and its off-diagonal part belongs to $\Blk$.

Let $R$ be the discarded upper triangle. At a cut $E$ after
block $i$, its upper rectangle has two parts, the rows before
$i$ against the columns after $i$, and row $i$ against
the columns after $i+1$. Each stack of weights factors
pointwise by an isometry on the range of the square root of
the sum of their squares. Then the two parts have ranks at
most $h_0$ and
$$
 \|ER(1-E)\|_1\le h_0\big(H(c_{i-1},c_i)+H(c_i,c_{i+1})\big)
                       \le4h_0\delta .
$$
The same estimate applies to the adjoint of the discarded lower
triangle. Lemma~\ref{tracecut} gives
$\|Y_j-WT_jW^*\|\le16\pi h_0\delta<\eps$.

\step{3} In the block $[a,b]=[c_{i-1},c_i]$ take
$$
       w=w[\min(a+1,b),b],\qquad L=U_a\mathcal T V_b^{[d]} .
$$
The difference $w_i-w$ is supported on at most two consecutive
positions at each point. Taking square roots separately on the
even and odd positions gives $w_i-w\in\FF_2$. Then replacing
$w_iT_jw_i$ by $wT_jw$ changes the individual blocks by an
element of $\J_b$.

Set $L^\sharp=g(L^*L)L^*$, where $g(t)=1/\max(t,\delta^2)$, and
define
$$
 \begin{aligned}
 [Z_1,\ldots,Z_{2m}]&=w\mathcal T V_b^{[d]}L^\sharp U_a\mathcal T w^{[d]},\\
 B_j&=wT_jw-Z_j^{\up}-(Z_{m+j}^{\up})^* .
 \end{aligned}
$$
The row factors through $dh_0$ columns by the factorization of
$L^*$, and is bounded since $\|L^\sharp\|\le1/\delta$.
Lemma~\ref{triang} puts both corrections in $\J_b$.
Their cut bounds are uniform since $EZ_j^{\up}F=EZ_jF$
and $FZ_j^{\up}E=0$. That is, $B_j\in(\Ord_b)_0$ and
\eqref{reduceeq} follows from $\Diag(\J_b)\subset\Blk$.

\step{4} Fix a point and a cut after position $k$. If $Ew=0$
or $wF=0$, the joint upper rectangle is zero. Otherwise
$a+1<k<b$, so $U_a=EU_a$, $V_b=FV_b$ and
$\|L\|\ge\delta$ by \eqref{eq:endpoints}. The matrix
$$
 \begin{pmatrix}
   L&U_a\mathcal T(wF)^{[d]}\\
   D&Ew\mathcal T(wF)^{[d]}
 \end{pmatrix}
 =
 \binom{U_a}{Ew}E\mathcal T F^{[d]}
       \begin{pmatrix} V_b^{[d]} & (wF)^{[d]}\end{pmatrix},
 \qquad D=Ew\mathcal T V_b^{[d]},
$$
has rank at most $r$. Multiplication on the left by
$(-DL^\sharp,1)$ annihilates the nonzero vector
$\binom{Lv}{Dv}$ in its range, where $v$ is any unit right
singular vector for $\|L\|$. Indeed, $L^\sharp Lv=v$.
The right block of the product is the joint upper rectangle
for the $B_j$ and their adjoints, since only $Z_j^{\up}$
contributes above the diagonal of $B_j$, and only
$Z_{m+j}^{\up}$ above that of $B_j^*$. Its rank is at most
$r-1$. The vector $v$ is chosen pointwise. The correction
itself is continuous by the definition of $L^\sharp$.
\end{proof}

\subsection{Nuclearity of the ordered matrix algebra}\label{sub:nuclear}

\begin{lemma}\label{local}
For any subdivision into consecutive blocks the algebra $\Blk$
is nuclear.
\end{lemma}
\begin{proof}
Let $e$ select the first position of each block. This projection
is full in $\Blk$. Indeed, consider a family supported on one
block diagonal $i-k=d$ with entries in $\FF_h$. By
\eqref{normfac} write each entry as a sum of $h$ outer products
of uniformly bounded columns and rows. Factoring each product
through the first position of block $k$ gives a sum of $h$
elements of $\Blk e\Blk$, since each block row and column is
used at most once for a fixed $d$.

The corner $e\Blk e$ is the closure of the scalar band families
over $C(X)$, with one position for each block. Fix $l\ge1$.
At each coordinate compress to all intervals $[j,j+l)$,
$j\in\Z$, meeting the finite order, padding with zeros outside
it. This gives a completely positive contraction into a product
of copies of $M_l(C(X))$. The product is nuclear, being a matrix
algebra over a commutative algebra. For the return map insert the
matrices in their intervals, add and divide by $l$. This map is
completely positive and unital, since each position belongs to
exactly $l$ intervals. Its image has bandwidth at most $l-1$.
The composite is
$$
           (x_{ik})\longmapsto
           \big((1-|i-k|/l)_+ x_{ik}\big).
$$
It converges in norm on each band family by summing over its
finitely many diagonals, and hence on $e\Blk e$. Nuclearity of
the corner and fullness of $e$ give the assertion.
\end{proof}

\begin{proof}[Nuclearity in Proposition~\ref{matrix}]
For arbitrary lengths we approximate each finite list in
$\Ord_0$ by a nuclear subalgebra of $\Ord$ containing the
whole diagonal algebra. We induct on the joint rank \eqref{joint}.
At rank zero the diagonal algebra itself suffices.

For positive rank apply Proposition~\ref{reduce} within $\eps/2$.
By induction there is a nuclear subalgebra $B_0\subset\Ord_b$
containing all diagonals, with $b_j\in B_0$ satisfying
$\|b_j-B_j\|<\eps/2$. Set
$$
       G=C^*(\Diag(B_0),\Blk)\subset\Ord',\qquad
       y_j=\Diag(b_j)+Y_j-\Diag(B_j)\in G .
$$
Since $\Blk$ is an ideal in $G$ and $G/\Blk$ is a quotient
of $B_0$, Lemma~\ref{local} gives nuclearity of $G$.
For every diagonal $D$, the diagonal blocks of $WDW^*$
are diagonal and its off-diagonal part belongs to $\Blk$,
as in Lemma~\ref{compress}. So $WDW^*\in G$, in particular
$WW^*\in G$. It follows that $W^*GW\subset\Ord$ is isomorphic
to a corner of $G$ and contains all diagonals. By \eqref{reduceeq}
we have $\|W^*y_jW-T_j\|<\eps$.

Since $\Ord_0$ is dense, extending the completely positive
contractions into matrix algebras from these subalgebras to
$\Ord$ by \cite{Arv} gives nuclearity of $\Ord$, and hence of
its quotient $\D$.
\end{proof}

\section{The two ranks of the quotient}\label{sec:ranks}

We first prove stable rank one by adjoining a bounded number
of positions, which disappear in the quotient. For real rank
zero we shall construct equivalent projections giving the two
sign estimates in \eqref{twoP}. In both arguments the implementing
unitaries must belong to the ordered algebra or its quotient.

\subsection{Band matrices}\label{sub:band}

Let $\Ord^{(k)}$ be the ordered algebra
obtained by appending $k$ positions at the right of each
interval of length $N_s$. For $a\in\Ord$ consider the condition
\begin{equation}\label{uniform}
   \inf_{k\ge0}\dist\big((a_s\oplus0_k)_s,\GL(\Ord^{(k)})\big)=0.
\end{equation}
The inverse of an invertible family is uniformly bounded.
Condition \eqref{uniform} passes to norm limits. Extension by
zero on additional positions and compression to ordered subsets
preserve membership in the ordered algebras, as is seen by
restricting the cuts.

\begin{lemma}\label{band}
Every bounded family $a$ with $a_{ij}=0$ for $|i-j|>w$, for some
$w$ independent of the coordinate, satisfies \eqref{uniform}.
\end{lemma}

\begin{proof}
Suppose $\|a\|\le1$ and fix $0<\delta<1$. We extend the polar
part of $a$ on the spectral subspace of $|a|$ for
$[\delta,\infty)$ to a continuous unitary. We first double
each site. Identifying the second coordinate of the codomain at site $j$ with
the second coordinate of the domain at site $j+L$ will leave only $L$ extra
positions, independently of $N$.

\step{1} For the pointwise polar decomposition $a=v|a|$ set
$$
 \Psi=\begin{pmatrix}f&d'\\d&-f^*\end{pmatrix},\qquad
 f=v\sin\vartheta(|a|),\quad d=\cos\vartheta(|a|),\quad
 d'=\cos\vartheta(|a^*|),
$$
where $\vartheta$ is smooth, real, odd and equal to $\pi/2$
on $[\delta,\infty)$. Then $\Psi$ is a continuous unitary
by functional calculus of
$\left(\begin{smallmatrix}0&a\\a^*&0\end{smallmatrix}\right)$.
In the order with two entries per site,
$\|\Psi_{ij}\|\le C_p(1+|i-j|)^{-p}$ for every $p$. Indeed,
truncating the cosine series of $g(\cos t)$ for smooth $g$
gives polynomial approximants of degree $n$ with error
$O_p(n^{-p})$ and hence matrices of bandwidth at most $nw$.

Write $E_i$ also for the cut on the doubled sites. For
$(y,x)=\Psi(u,z)$ we have
\begin{equation}\label{energy}
 \left|\|E_i y\|^2+\|E_i x\|^2-\|E_i u\|^2-\|E_i z\|^2\right|
 \le D_i:=\sum_{j=1}^N\omega_{i-j}(|u_j|^2+|z_j|^2)
\end{equation}
with $\omega_j=C(1+|j|)^{-14}$. In fact the $(j,k)$ entry of
$\Psi^*[E_i,\Psi]$ is bounded by
$C'(1+|j-i|+|k-i|)^{-16}$. In each summand the intermediate
site $t$ and $k$ lie on opposite sides of the cut, so
$|j-t|+|t-k|\ge|j-i|+|k-i|$. Use $p=18$ and sum the remaining
factor $(1+|j-t|)^{-2}$ over $t$. Summing rows and columns
and using $2ab\le a^2+b^2$ gives \eqref{energy}.

\step{2} Take $K=\sum_j(1+|j|)^{10}\omega_j$ and choose an
integer $L>2^{10}K$. For $N\ge L$ impose
$$
  (y,x)=\Psi(u,z),\qquad z=(\ell,x_1,\ldots,x_{N-L}),\qquad
  r=(x_{N-L+1},\ldots,x_N),
$$
where $\ell\in\C^L$. Every solution satisfies
$\|y\|^2+\|r\|^2=\|\ell\|^2+\|u\|^2$.
Extend vectors by zero. By \eqref{energy} and, for $i>N$,
the norm identity,
$$
 G_i:=\|E_i y\|^2+\sum_{i-L<j\le i}|x_j|^2
       \le\|E_i u\|^2+\|\ell\|^2+D_i \qquad(i\ge1).
$$

Fix $c$, take $v_i=(1+|i-c|/L)^{-10}$ and
$S=\sum_{i\ge1}v_iG_i$. Since $v_i\le v_j(1+|i-j|)^{10}$,
$$
 \sum_{i\ge1}v_iD_i\le K\sum_{j=1}^N v_j(|u_j|^2+|z_j|^2)
 \le K\left(\sum_{j=1}^Nv_j|u_j|^2+\|\ell\|^2+\frac{2^{10}}L S\right).
$$
Indeed, for $j>L$ the term $|z_j|^2=|x_{j-L}|^2$ occurs
in each $G_i$ with $j-L\le i<j$, where $v_i\ge2^{-10}v_j$.
Since $2^{10}K/L<1$ and $\sum_i v_i$ is bounded independently
of $c,N$, summation gives
\begin{equation}\label{weighted}
 S\le C_L\left(\|\ell\|^2+\sum_{i\ge1}v_i\|E_i u\|^2\right).
\end{equation}
Then $\ell=0$ and $u=0$ force $x=0$. The square system for $x$
is invertible, and $U\colon(\ell,u)\mapsto(y,r)$ is a continuous
unitary.

Taking $c=i$ in \eqref{weighted} bounds $|x_i|$ uniformly for unit vectors $(\ell,u)$.
For the standard basis vector $e_j$ with $j>L$ and $i<j-L$ it gives
$$
 |y_i|^2\le S\le C_L\sum_{k\ge j-L}(1+|k-i|/L)^{-10}.
$$
It follows, using $\|U\|=1$ for $j-i\le L$, that
\begin{equation}\label{eq:upperU}
              |U_{ij}|\le C'_L(1+j-i)^{-4}\qquad(j>i).
\end{equation}

\step{3} We prove that $U$ belongs to the ordered algebra.
First, at every cut $E=E_i$ of the order of length $N+L$,
\begin{equation}\label{eq:lowerU}
              \dist(FUE,\FF_h)<1/4
\end{equation}
for a fixed $h$. For $i>N$ there are at most $L$ remaining
rows. Otherwise take $E\xi=(\ell,u)$. Since $E_i u=u$,
the lower estimate in \eqref{energy} and the norm identity give
$$
 \|FUE\xi\|^2\le\|\ell\|^2+\sum_{i-L<j\le i}|x_j|^2+D_i .
$$
By the uniform bound on $|x_j|$, terms of $D_i$ with
$|i-j|>k$ contribute at most $\|\xi\|^2/256$ for some fixed
$k$. The remaining terms on the right give $\|J\xi\|^2$
for a continuous matrix $J$ with at most $h=2L+2(2k+1)$
rows. For $R=\lambda(J^*J+\lambda)^{-1}$, $\|R\|\le1$ and
$\|JR\|\le\sqrt\lambda/2$. Thus, $\|FUE R\|^2\le\lambda/4+1/256$
and $FUE(1-R)=FUE(J^*J+\lambda)^{-1}J^*J\in\FF_h$.
Taking $\lambda$ small proves \eqref{eq:lowerU}.

Delete the entries with $j-i>M$ from $U$, obtaining
$T=U-D$. By \eqref{eq:upperU}, $\mu=\|D\|=O(M^{-3})$.
Take $\mu<1/4$ and set $V=(T^*)^{-1}$. We claim that
$FVE\in\FF_{h+M}$. Set $F'=1-E_{\max(i-M,0)}$ and
$B=F'VE$. Since $TF=F'TF$, we have $FT^*B=0$.
By \eqref{eq:lowerU} and the at most $M$ extra columns, write
$EU^*F'=XY+R$, where $XY\in\FF_{h+M}$ and $\|R\|<1/4$.
Then
$$
         B=UU^*B=UXYB+(UR+UF D^*)B .
$$
The coefficient of $B$ on the right has norm less than $1/2$.
Inverting one minus this coefficient gives the claim since
$FVE=FB$.

It remains to truncate the upper diagonals of $V$. For a
bounded family $A$ take
$g_A(k)=\sup_{s,i}\|E_i A_s F_{i+k}\|$, $k\ge0$, with
$F_j=0$ beyond the last site. By \eqref{eq:upperU},
$\sum_k g_U(k)<\infty$. In $V=U+UD^*V$, insert the cut
at $i+k$ after $U$. Since $D^*$ is lower triangular,
$$
 g_V(2k)\le g_U(2k)+\mu g_V(k)+\mu\|V\|g_U(k).
$$
By monotonicity, for every $m$,
$$
 (1-2\mu)\sum_{k=0}^m g_V(k)
        \le 2(1+\mu\|V\|)\sum_{k\ge0}g_U(k).
$$
Thus, the upper diagonals of $V$ are summable in norm, since
the $j$-th has norm at most $g_V(j-1)$. Truncating them
preserves the lower rectangles. Then $V$ is ordered, and
so is $U$, since $\|V-U\|\le\mu/(1-\mu)\to0$.

\step{4} Take $U'(u,\ell)=U(\ell,u)$. This permutation moves
at most $L$ positions across each cut in either direction.
For $u$ in the indicated spectral subspace and $\ell=0$,
$du=0$ and $fu=vu$, so $x=z=0$ solves the equations and
$U'(u,0)=(vu,0)$. For $N<L$ use $\Psi\oplus1_{L-N}$
for $U'$, with the same property. It follows that the invertible
$U'((|a|\oplus0_L)+\delta1)$ has inverse norm at most
$1/\delta$ and is within $3\delta$ of $a\oplus0_L$.
\end{proof}

\subsection{Stable rank one of the quotient}\label{sub:stable}

We use Lemma~\ref{band} on a Schur complement whose number of
positions per block is bounded, even when the original blocks
have arbitrarily large size.

\begin{lemma}\label{eliminate}
Let $B$ be an invertible block diagonal element of the ordered
algebra for a subdivision into consecutive blocks. If $C\in\Blk$,
then $B+C$ satisfies \eqref{uniform}.
\end{lemma}
\begin{proof}
By approximation we may take $C=XY$, where $Y$ maps into
a fixed number of auxiliary positions per block and $X$ maps
back. Both maps are bounded and have finite block bandwidth.
Indeed, for each block row reserve $h$ positions per
displacement, where $h$ bounds the factorizations of the
blocks of $C$, and use \eqref{normfac} for each pair.

As $B^{-1}$ is block diagonal, $1+YB^{-1}X$ is banded in
the scalar order on the auxiliary positions. By
Lemma~\ref{band}, given $0<\eta<1$, we can choose $k$
and a perturbation $R$ in the enlarged auxiliary ordered
algebra such that $\|R\|<\eta$ and
$(1+YB^{-1}X)\oplus0_k+R$ is invertible. Take
$$
     B'=B\oplus1_k,\qquad X'=X\oplus1_k,\qquad Y'=Y\oplus(-1_k).
$$
The two Schur complements of
$$
       \begin{pmatrix}B'&X'\\-Y'&1+R\end{pmatrix}
$$
are $1+R+Y'(B')^{-1}X'$ and $B'+X'(1+R)^{-1}Y'$.
The first is the invertible element just obtained. Hence, the
second is invertible and differs from $(B+XY)\oplus0_k$ by
at most $\|X'\|\,\|Y'\|\eta/(1-\eta)$, uniformly in $k$.

For membership in the ordered algebra, place each auxiliary
block just after its original block and the two sets of $k$
extra positions at the end. The rectangular maps $X',Y'$,
extended by zero, have bounded cut factorizations, since only
boundedly many block pairs meet any cut and each pair has one
side of bounded size. Extension by zero, multiplication and
compression therefore set the second complement in
$\Ord^{(k)}$. Inverse closedness gives the assertion.
\end{proof}

\begin{proof}[Stable rank one in Proposition~\ref{matrix}]
We prove \eqref{uniform} for $T\in\Ord_0$ by induction on the
joint rank \eqref{joint} of the one-element list $T$, allowing
arbitrary lengths. At rank zero use Lemma~\ref{band}. Otherwise,
for $0<\eta<1/2$, apply Proposition~\ref{reduce} within
$\eta/3$. Write
$$
       Y+1-WW^*=\Diag(A)+C,\qquad
       A=B_1+(1-w_i^2)_{s,i},\qquad C\in\Blk .
$$
Here $Y=Y_1$, and $C\in\Blk$ follows from \eqref{reduceeq}
and the off-diagonal formula for $WW^*$. Adding the diagonal
$1-w_i^2$ leaves the reduced rank unchanged.

By induction append the same number of positions to each block
and choose an invertible block diagonal $B$ within $\eta/3$
of $\Diag(A)$ extended by zero. Extend $W$ by zero rows to an
isometry $W_0$, and $C$ by the identity on the new positions
to $C_0$. Then $C_0$ belongs to the enlarged block algebra
$\Blk$, and
$$
     \|B+C_0-(W_0TW_0^*+1-W_0W_0^*)\|<2\eta/3 .
$$
Lemma~\ref{eliminate} gives an invertible within $\eta/3$
of $(B+C_0)\oplus0_k$ for some $k$ positions at the end
of the whole order.

Denote $V=W_0\oplus1_k$. The corner of this invertible on
$1-VV^*$ is within $\eta$ of its unit and the cross terms
have norm at most $\eta$. Eliminating that corner and compressing
by $V$ gives an invertible within $\eta+\eta^2/(1-\eta)$
of $T\oplus0_k$. It belongs to $\Ord^{(k)}$ by compression
to the old blocks and the last $k$ positions, followed by
Lemma~\ref{compress}. Letting $\eta$ tend to zero proves
\eqref{uniform} by induction and density.

Removing the last $k$ positions and passing to $\D$ gives
a unital homomorphism $\Ord^{(k)}\to\D$, since all product
errors factor through $k$ columns. Its images of the
approximating invertibles prove $\sr(\D)=1$.
\end{proof}

\subsection{A finite recurrence for self-adjoint matrices}\label{sub:finite}

For $a\in\D_+$ and $\eps>0$ we shall construct projections
$P,Q$ and a unitary $U$ in $\D$ such that
\begin{equation}\label{twoP}
 UPU^*=Q,\qquad PaP\ge(7\eps/16)P,\qquad
   (1-Q)a(1-Q)\le(9\eps/16)(1-Q).
\end{equation}
We first realize a triangular matrix by a recurrence with
$h$ variables at each site. This gives a block tridiagonal
matrix whose Schur complement approximates the prescribed
self-adjoint matrix.

\begin{lemma}\label{realization}
If each $F_i a E_i$ is within $\delta$ of $\FF_h$, the strict lower
triangle of $a$ can be approximated to within $2N\delta$ by a strictly
lower triangular matrix whose $(j,i)$ entry for $j>i$ equals
$$
                  C_j A_{j-1}\cdots A_{i+1} B_i
$$
with all intermediate dimensions $h$. Empty products are identities.
Every lower cut of this matrix factors through $h$ columns.
\end{lemma}
\begin{proof}
Choose continuous contractions $R_i$ with $h$ columns supported in
$F_i$ such that $G_i=R_iR_i^*$ satisfies
$\|(1-G_i)F_i a E_i\|<2\delta$. Indeed, compress the first factor
$X$ of an approximant $XY$ to $F_i$, and take
$R_i=X(X^*X+\eta)^{-1/2}$. We use
$\|(1-R_iR_i^*)X\|\le\sqrt\eta$ and choose $\eta$ small enough
for the given second factor.

Write $e_i$ for the $i$-th coordinate vector. For a vector
$\xi$, the exact tail $t_i=F_i aE_i\xi$ and its approximation
$y_i$ satisfy, starting with $t_0=y_0=0$,
$$
 t_i=F_i(t_{i-1}+ae_i\xi_i),\qquad
 y_i=G_i F_i(y_{i-1}+ae_i\xi_i).
$$
At step $i$ take $e_i^*y_{i-1}$ as the $i$-th coordinate of the image. The map
$z\mapsto(e_i^*z,G_iF_i z)$ is contractive. Then the norm
of the vector consisting of all coordinate errors so far and
$y_i-t_i$ increases by at most
$\|(1-G_i)t_i\|\le2\delta\|\xi\|$ at each step. This proves
the estimate.

Writing $y_i=R_i\zeta_i$ gives
\begin{equation}\label{eq:recurrence}
 \zeta_i=B_i\xi_i+A_i\zeta_{i-1},\qquad e_i^*y_{i-1}=C_i\zeta_{i-1},
\end{equation}
where $\zeta_0=0$, $B_i=R_i^*F_i a e_i$,
$A_i=R_i^*F_iR_{i-1}$, $C_i=e_i^*R_{i-1}$ and $R_0=0$.
Iteration gives the formula for the entries. For vectors supported
through site $i$ all later coordinate maps factor through $\zeta_i$.
\end{proof}

\begin{lemma}\label{pencil}
Let $a=a^*$ have cut bound $h\ge1$. At each coordinate there are
arbitrarily close self-adjoint approximants $b$ and a continuous
matrix $B$ with at most $l=4(1+2h)$ columns such that
\begin{equation}\label{pencileq}
           b+\ii BB^*\text{ is invertible},\qquad [b,E]\in\FF_l
                           \text{ at every cut}.
\end{equation}
\end{lemma}
\begin{proof}
For $N\le2$ take $b=a$, $B=1_N$. Otherwise use
Lemma~\ref{realization} with arbitrarily small $\delta$ for the
lower triangle and use its adjoint above the diagonal. In the
notation of \eqref{eq:recurrence}, take
$\zeta=(0,\zeta_1,\ldots,\zeta_{N-1})^{\mathrm t}$.
Then $L\zeta=R\xi$ and the image of $\xi$ under the strictly lower triangular approximant is $C\zeta$, where $C$
is block diagonal with entries $C_j$, $R_{i+1,i}=B_i$, and $L$
has identity on the diagonal and $-A_i$ in position $(i+1,i)$.
Other entries of $R$ and other off-diagonal entries of $L$ are zero.
Use zero at unused endpoints. The auxiliary corner of
$$
       H_0=\begin{pmatrix}
             a_{\mathrm{diag}}&C&R^*\\ C^*&0&-L^*\\ R&-L&0
            \end{pmatrix}
$$
is invertible, with inverse
$\left(\begin{smallmatrix}0&-L^{-1}\\-(L^*)^{-1}&0\end{smallmatrix}\right)$.
Its Schur complement is
$$
           a_{\mathrm{diag}}+CL^{-1}R+(CL^{-1}R)^*.
$$
With $d=1+2h$ positions at each site $H_0$ is block
tridiagonal. As in the proof of Lemma~\ref{prop:one}, add
$\eta 1_d$ at each $(j,j+2)$ and $(j+2,j)$ to
obtain $H$. For sufficiently small $\eta>0$ the auxiliary corner
remains invertible and its Schur complement changes arbitrarily little,
uniformly on this fixed compact space. For the original and auxiliary groups set
$$
  D=\binom{1}{-H_{22}^{-1}H_{21}},\qquad
  HD=\binom{b}{0},\qquad B^*=J^*D,
$$
where $J$ includes the first two sites. So $b$ is the
Schur complement. Every vector in $\ker H$ is determined by
its first two sites, since row $j$ solves for site $j+2$.
It follows that $\ker b\cap\ker B^*=0$ pointwise, and taking
imaginary parts gives invertibility of $b+\ii BB^*$.
If $\widetilde E$ is the cut at the same site in both groups,
then
$$
                   [b,E]=D^*[H,\widetilde E]D .
$$
The commutator in the middle is supported on at most four
sites by bandwidth two. This gives the asserted bound.
\end{proof}

\subsection{Two projections obtained by diagonal scaling}\label{sub:twoprojections}

Fix one coordinate of length $N$ and the data $b,B,l$ of
\eqref{pencileq}. Add one site of dimension $N$ after the $N$
scalar sites. The cuts $E=E_k,\ F=1-E$, $1\le k\le N$,
include the cut before the added site. Take
$$
 b_0=b\oplus0_N,\qquad C_0=(b+\ii BB^*)^{-1}\oplus0_N .
$$
Then
\begin{equation}\label{C0}
 (1-C_0b_0)E\in\FF_l,\qquad [b_0,E]\in\FF_l .
\end{equation}
Indeed the first expression is $\ii C_0(BB^*\oplus0_N)E$.

The next two lemmas concern this fixed coordinate. For a
family $Z=Z_M$, $M>1$, we use the notation
$$
 Z\in\FF_d+o(1)\quad\Longleftrightarrow\quad
            \dist(Z_M,\FF_d)\longrightarrow0
                      \quad(M\to\infty)
$$
in the supremum norm over $X$. For sums we add the column
bounds. Taking adjoints or multiplying on either side by a
matrix bounded in $M$ preserves the bound. The rate of
convergence may depend on $N$. The number of columns in the
final estimate must be independent of $N$.

Set
$$
 \widehat b=\begin{pmatrix}b&\nu1_N\\ \nu1_N&0\end{pmatrix},
 \qquad \nu=M^{-N-1},\qquad
 \Lambda=\diag(\Lambda_1,\ldots,\Lambda_N,\Lambda_{N+1}1_N),\quad \Lambda_j=M^{1-j}.
$$
The off-diagonal entries make $\widehat b$ invertible.
Then $H=\Lambda\widehat b\Lambda$ has continuous positive and negative
spectral projections $R_+,R_-$. Let $p,n$ be the orthogonal
projections onto $\Lambda\ran R_+$ and $\Lambda\ran R_-$, respectively,
and take $q=1-n$. These projections are continuous, since
$\Lambda$ is invertible. We have $\ran q=\Lambda^{-1}\ran R_+$ and
\begin{equation}\label{ineqsign}
 p\widehat b p\ge0,\qquad n\widehat b n\le0,\qquad
 n\widehat b p=0 .
\end{equation}
Indeed these are the sign and orthogonality relations for the
form $H$ on its two spectral subspaces.

\begin{lemma}\label{projest}
At every indicated cut,
$$
                  [E,p],\ [E,q]\in\FF_{4l}+o(1).
$$
\end{lemma}
\begin{proof}
Take $P=p$ or $n$. For $z=P\xi$, take $w=\Lambda^{-1}z$.
Since $w$ lies in a single spectral subspace of $H$,
$$
 \||H|^{1/2}w\|^2=|\langle z,\widehat b z\rangle|
           \le\|\widehat b\|\|z\|^2 .
$$
At the cut $k$ take $m^2=\Lambda_k\Lambda_{k+1}$, $m>0$. Split
$$
 w_{\mathrm{lo}}=m^2(m^2+|H|)^{-1}w,\qquad w_{\mathrm{hi}}=w-w_{\mathrm{lo}},\qquad z_i=\Lambda w_i
       \quad(i=\mathrm{lo},\mathrm{hi}).
$$
Both $z_i$ lie in $\ran P$. By scalar functional calculus,
$\|w_{\mathrm{hi}}\|\le m^{-1}\||H|^{1/2}w\|$ and
$\|Hw_{\mathrm{lo}}\|\le m\||H|^{1/2}w\|$. That is,
$$
 \|Fz_{\mathrm{hi}}\|\le C(\Lambda_{k+1}/m)\|\xi\|,\qquad
 \|Eb_0z_{\mathrm{lo}}\|\le(Cm/\Lambda_k+\nu M^N)\|\xi\| .
$$
For the latter use $\widehat b z_{\mathrm{lo}}=\Lambda^{-1}Hw_{\mathrm{lo}}$ and
$\|z_{\mathrm{lo}}\|\le M^N\|\xi\|$. Both ratios equal $M^{-1/2}$
and $\nu M^N=M^{-1}$. In
$$
 Ez_{\mathrm{lo}}=(1-C_0b_0)Ez_{\mathrm{lo}}+C_0[b_0,E]z_{\mathrm{lo}}+C_0 Eb_0z_{\mathrm{lo}}
$$
the first two terms as maps of $\xi$ factor exactly through
$2l$ columns in total by \eqref{C0}. The last is $o(1)$
since $C_0$ is fixed. Now
$(1-P)Ez=(1-P)(Ez_{\mathrm{lo}}-Fz_{\mathrm{hi}})$. It follows that $(1-P)EP\in\FF_{2l}+o(1)$.
Subtracting the adjoint gives the asserted bound for
$[E,P]$, and $q=1-n$.
\end{proof}

\subsection{Equivalence and passage to the quotient}\label{sub:eqprojections}

Since $\ran q=\Lambda^{-2}\ran p$, we pass from $p$ to $q$
by changing the diagonal scale successively at the cuts. Take
$$
 L_0=1,\quad L_{N+1}=\Lambda_{N+1}^2\Lambda^{-2},\quad
 L_k=m^2\Lambda^{-2}E_k+F_k,\quad m^2=\Lambda_k\Lambda_{k+1}
                      \quad(1\le k\le N).
$$
Let $p_j$ be the orthogonal projection onto $L_j\ran p$.
Then $p_0=p$ and $p_{N+1}=q$.
For a fixed cut $k$ we divide the product of rotations at
$p_k$. On the way from $p$ to $p_k$ the changes of scale
fix $F_k$. On the way from $q$ back to $p_k$ they fix
$E_k$ after scalar normalization. On each side two fixed right factors
suffice to estimate the entire product.

\begin{lemma}\label{longrot}
There is a continuous unitary $V$ with $VpV^*=q$ such that
at every indicated cut
$$
                      [E,V]\in\FF_{24l}+o(1).
$$
\end{lemma}
\begin{proof}
For $1\le j\le N+1$ let $U_j$ be the polar unitary of
$Z_j=p_jp_{j-1}+(1-p_j)(1-p_{j-1})$. The positive invertible
$L_jL_{j-1}^{-1}$ carries $\ran p_{j-1}$ onto $\ran p_j$.
By positivity of this matrix and its inverse neither range
contains a nonzero vector orthogonal to the other. Then $Z_j$
is invertible and $U_jp_{j-1}U_j^*=p_j$. Also
\begin{equation}\label{eq:polarstep}
       U_j-1=A_j(p_j-p_{j-1}),\qquad \|A_j\|\le2 .
\end{equation}
Indeed, write $U_j-1=Z_j-1+U_j(1+|Z_j|)^{-1}(1-|Z_j|^2)$
and use $\|p_j-p_{j-1}\|\le1$ and
$$
 Z_j-1=(1-2p_j)(p_j-p_{j-1}),\qquad
 1-|Z_j|^2=(p_j-p_{j-1})^2 .
$$
We take $V=U_{N+1}\cdots U_1$.

\step{1} Fix $E=E_k$, $F=1-E$ and $m^2=\Lambda_k\Lambda_{k+1}$.
We shall use the pairs $(P,G)=(p,F),(q,E)$. Take
$X_P=(1-G)PG$. For either pair we claim
\begin{equation}\label{mid}
 X_P\in\FF_{4l}+o(1),\qquad
 p_k(1-P)G=A X_P+Z+o(1),\qquad Z\in\FF_{2l},
\end{equation}
where $A$ is bounded in $M$. The first assertion follows
from Lemma~\ref{projest}. For the second, take
$$
 T=L_k\Lambda(1+H/m^2)\Lambda^{-1}
   =L_k+(E+F\Lambda^2/m^2)\widehat b
   =F+Eb_0+\Delta .
$$
Here $\|\Delta\|\to0$, since
$\|L_k-F\|,\|F\Lambda^2/m^2\|\le1/M$. As $1+H/m^2$ is
invertible on $\ran R_+$, $T$ maps $\ran p$ bijectively
onto $\ran p_k$. Let
$Y=(pT^*Tp+1-p)^{-1}pT^*p_k$, so $pY=Y$ and $TY=p_k$.

Although $Y$ need not be uniformly bounded, for $G_0=C_0E+F$
we have
$$
 G_0T=1+G_0\Delta+Z_0,\qquad
 Z_0=(C_0b_0-1)E+C_0[E,b_0]\in\FF_{2l}
$$
by \eqref{C0}. Then for large $M$
$$
 Y=(1+G_0\Delta)^{-1}G_0p_k
       -(1+G_0\Delta)^{-1}Z_0Y .
$$
The first term is bounded in $M$ and the second factors
exactly through $2l$ columns. In
$p_k(1-P)G=Y^*pT^*(1-P)G$ use this decomposition before
replacing $T^*$ in the bounded term by $F+b_0E$. Now
$$
 \begin{aligned}
 p(F+b_0E)(1-p)F&=p(1-b_0)EpF,\\
 p(F+b_0E)(1-q)E&=pb_0(1-q)E-p(1-b_0)FqE .
 \end{aligned}
$$
Since $p\widehat b(1-q)=0$ by \eqref{ineqsign}, the first
term in the second line has norm at most $\nu$. This proves
\eqref{mid}.

\step{2} Write $V=V_2V_1$, where $V_1=U_k\cdots U_1$.
We consider $W=V_1$ starting at $P=p$, and $W=V_2^*$
starting at $P=q$. The diagonal matrices $D_j$ taking
$\ran P$ onto $\ran p_j$, in the order of the rotations, are
$$
 \begin{array}{lll}
 P=p:&D_j=L_j & (j=0,\ldots,k),\\[2pt]
 P=q:&D_{N+1}=1,\quad
 D_j=E_j+\dfrac{\Lambda^2}{\Lambda_j\Lambda_{j+1}}F_j
     &(j=N,\ldots,k).
 \end{array}
$$
In the second line we have normalized $L_j L_{N+1}^{-1}$
by its first diagonal entry. In either order the $D_j$
decrease entrywise from the identity and fix $G$. Thus,
$S_j=D_kD_j^{-1}$ is also a contraction fixing $G$.
Since $(1-p_j)D_jP=0$ and $p_jS_j=p_jS_jp_k$, we have
$$
 (p_j-P)G=
 -\big((1-p_j)(1-D_j)+p_j(1-S_j)\big)X_P
       +p_jS_jp_k(1-P)G .
$$
Thus, every difference of successive projections multiplied on
the right by $G$ is a sum of two terms with fixed right factors
$X_P$ and $p_k(1-P)G$ and bounded left coefficients.

By \eqref{eq:polarstep} the same holds for each rotation minus
the identity, multiplied on the right by $G$. For the reverse
order use the polar unitary of $Z_j^*$. Expanding $W-1$
as a telescoping sum therefore gives
$$
     (W-1)G=B X_P+C p_k(1-P)G\in\FF_{6l}+o(1)
$$
by \eqref{mid}. The coefficients $B,C$ are bounded in $M$
for fixed $N$. The number of columns is independent of $N$
because the right factors are common to the whole sum.

Finally $G(W-1)=-((W-1)G)^*W$. Since $G=E$ or $1-E$,
$[E,W]\in\FF_{12l}+o(1)$ for $W=V_1,V_2^*$.
Taking adjoints and applying the product rule to $V_2V_1$
proves the lemma.
\end{proof}

\begin{proof}[Real rank zero in Proposition~\ref{matrix}]
Fix $\eps>0$. Lift $a\in\D_+$ positively, approximate the lift by a self-adjoint
element of $\Ord_0$ within $\eps/32$ and subtract $(\eps/2)1$.
Apply Lemma~\ref{pencil} within $\eps/32$ at each coordinate, with
one common $l$. The resulting family $b$ belongs to $\Ord_0$ and
its image differs from $a-(\eps/2)1$ by at most $\eps/16$.

At coordinate $s$ choose $M$ so large that $\nu<N^{-3}$
and the commutators of $p,q,V$ with all $N=N_s$ cuts have
distance less than $N^{-3}$ from $\FF_{24l}$. This is
possible by Lemmas~\ref{projest} and~\ref{longrot}. Write
$\kappa_s(X)=E_NXE_N$ on the first $N$ positions.
Applying Lemma~\ref{realization} to both triangles of each
compression gives approximants with cut bound $24l$ and
error at most $4N^{-2}$. That is, the compressed families belong
to $\Ord$, since norm-null families belong to $\J$.

For $X=p,q,V,V^*,b_0$, the family $E_NXF_N$ has distance
at most $N^{-3}$ at each coordinate from $\FF_{24l}$.
Consequently, for every bounded family $Y$,
$$
       \kappa_s(XY)-\kappa_s(X)\kappa_s(Y)=(E_NXF_N)(F_NYE_N)
$$
defines an element of $\J$. It follows first for words and
then by continuity that compression induces a homomorphism
from $C^*(1,p,q,V,b_0)$ into $\D$. In particular the images
$P,Q,U$ of $p,q,V$ are projections and a unitary satisfying
$UPU^*=Q$.

Since $\|\widehat b-b_0\|=\nu\to0$, \eqref{ineqsign} gives
$P\bar bP\ge0$ and $(1-Q)\bar b(1-Q)\le0$, where $\bar b$
denotes the image of $b$ in $\D$. The bound
$\|\bar b-(a-(\eps/2)1)\|\le\eps/16$ gives \eqref{twoP}.

Finally let $x=x^*\in\D$ and apply \eqref{twoP} to $a=x_+$.
Let $v$ be the polar part of $a^{1/2}P$, which belongs to $\D$
since $PaP$ is bounded below in its corner. Take $v=0$ if $P=0$.
Set $f=vv^*$ and $s=vU^*a^{1/2}+x_-^{1/2}$. Since $v^*v=P$
and $fx_-=0$, direct multiplication gives
$$
 s^*(2f-1)s=a^{1/2}Qa^{1/2}-x_-,\qquad
 \|x-s^*(2f-1)s\|=\|(1-Q)a(1-Q)\|\le9\eps/16 .
$$
By Subsection~\ref{sub:stable}, we may approximate $s$ by an
invertible $t$. Then
$t^*(2f-1)t$ is self-adjoint and invertible and can be chosen within
$\eps$ of $x$. This proves Proposition~\ref{matrix}.
\end{proof}

\section{Lifting the endomorphism}\label{sec:extensionAF}

To preserve \eqref{ob} and obtain a simple limit, we use two
orthogonal homomorphisms $\gamma,\psi\colon L\to L$. The first
lifts $\theta$ and the second takes nonzero elements to full
elements. The bound on $\rho(\psi(1_L))$ will allow us to
use just one copy of $w$ at each stage in Section~\ref{sec:limit}.
$$
 \begin{CD}
      L @>{\gamma}>> L\\
      @V{\rho}VV @VV{\rho}V\\
      D @>{\theta}>> D
 \end{CD}
 \qquad\qquad
 \Phi=\gamma+\psi,\qquad J_0=\varinjlim(L,\Phi).
$$

\begin{proposition}\label{prop:fullmap}
Let $D,\theta,q_0,w,f_1,f_2$ be as in Proposition~\ref{coeff}.
There are a separable unital nuclear $C^*$-algebra $L$ of real
rank zero and stable rank one, a unital
surjection $\rho\colon L\to D$ and a projection $q\in L$ with
$$
                 \rho(q)=q_0,\qquad 1_L\precsim q^{\oplus2}.
$$
There are homomorphisms $\gamma,\psi\colon L\to L$
with orthogonal ranges
such that $\Phi=\gamma+\psi$ is injective and
\begin{gather}
 \rho\gamma=\theta\rho,\qquad
 \rho(\psi(1_L))^{\oplus2}\precsim w,\qquad
 \Phi(1_L)^{\oplus2}\precsim 1_L,\label{sizing}\\
 \psi(x)\text{ is full in }L\qquad(0\ne x\in L).\label{fullness}
\end{gather}
\end{proposition}

\subsection{Two shifts over an AF algebra}

By Elliott and R\o rdam \cite[Corollary~3.5(i)]{ER} there is a
simple infinite-dimensional unital AF algebra $F$ which embeds
unitally in every unital $C^*$-algebra of real rank zero without
nonzero finite-dimensional representations. This applies in
particular to each nonzero corner of $F$.

Take a unital copy of $M_2\oplus M_3$ in $F$ by
\cite[Corollary~2.4]{ER}. In its second summand, take $h=e_{11}$
and $z_i=e_{i+1,1}$, $i=1,2$. Fix a unital embedding
$\eta\colon F\to hFh$ and set
$$
 h_n=\eta^n(1_F),\quad a_n=h_n-h_{n+1},\quad
 p_k=1_F-h_k,\quad z_{i,n}=\eta^n(z_i).
$$
Then $h^{\oplus3}\precsim1_F$, $z_i\in a_0Fh$ and
$z_i^*z_j=\delta_{ij}h$. The hereditary AF algebra
$J=\overline{\bigcup_k p_kFp_k}$ is simple and nonunital.
In $\Mcal(J)$, take
$$
 S_i=\sum_{n\ge0}z_{i,n}a_{n+1}
   =\begin{pmatrix}
      0&z_i a_1&0&\cdots\\
      0&0&z_{i,1}a_2&\ddots\\
      0&0&0&\ddots\\
      \vdots&\vdots&\vdots&\ddots
     \end{pmatrix}
     \qquad(i=1,2).
$$
The sums converge strictly, since the partial sums are contractions
and multiplication on either side by $p_k$ leaves only finitely
many terms. We have $S_i^*S_j=\delta_{ij}(1_{\Mcal(J)}-a_0)$.

\begin{lemma}\label{afshift}
The algebra $K=C^*(1_{\Mcal(J)},J,S_1,S_2)$ embeds unitally in $F$.
\end{lemma}
\begin{proof}
For $n\ge1$ complete the first $n$ terms of each shift by
$$
 T_{i,n}=\sum_{j<n}z_{i,j}a_{j+1}+z_{i,n}\in F,\qquad
                    T_{i,n}^*T_{j,n}=\delta_{ij}h .
$$
For $n=2l$ we shall find a unitary $W\in F$ such that
\begin{equation}\label{shiftmatch}
 Wp_l=p_l,\qquad
 \|WT_{i,n}W^*-T_{i,2n}\|\le\pi/\sqrt l\qquad(i=1,2).
\end{equation}

\step{1} take $A_i=T_{i,n}$, $B_i=T_{i,2n}$, $f=h_{n+2}$.
The two pairs agree on $1-f$. Let
$$
 d=\sum_i B_i f A_i^*,\qquad \Lambda(x)=\sum_i B_i x B_i^* .
$$
Then $d^*d=\sum_i A_ifA_i^*\le a_n$,
$dd^*=\Lambda(f)\le h_{n+1}$ and $dA_i=B_if$.
As $a_nB_i=z_{i,n}a_{n+1}$, $d^*d$ is orthogonal to the
ranges of both $B_i$. The rotation
$\exp(\tfrac\pi2(d-d^*))$ fixes the common part $A_i(1-f)$
and carries $A_i$ to $B_i$ by left multiplication.

The map $\Lambda$ is multiplicative on $hFh$ and maps
$h_kFh_k$ into $h_{k-1}Fh_{k-1}$ for $1\le k\le n+1$.
For $0\le j\le l$, set $d_j=\Lambda^j(d)$ and $P_j=d_j^*d_j$.
Then $d_j$ is a partial isometry in $h_{n-j}Fh_{n-j}$.
Since $P_0$ annihilates the range of $\Lambda$, applying
$\Lambda^j$ gives
$$
       P_jP_k=P_jd_kd_k^*=0\qquad(0\le j<k\le l).
$$

\step{2} Distribute the rotation over these $l+1$ positions.
For $0\le t\le1$, take 
$$
 w_j(t)=\exp\left(\frac\pi2\left(1-\frac{(j-t)_+}{l}\right)
                         (d_j-d_j^*)\right),\qquad
 W(t)=w_l(t)\cdots w_0(t).
$$
All the factors fix $p_l$. Since $w_l(0)=1$ and
$w_j(1)=1+\Lambda(w_{j-1}(0)-1)$ for $j\ge1$, we have
$$
 W(1)=\big(1+\Lambda(W(0)-1)\big)w_0(0),\qquad W(1)A_i=B_iW(0),
$$
using $\Lambda(x)B_i=B_ix$ for $x\in hFh$.

Let $D_j$ be the conjugate of $d_j$ by
$w_l(t)\cdots w_{j+1}(t)$. The initial projections
$D_j^*D_j=P_j$ are mutually orthogonal, since the later
rotations fix $P_j$. Hence,
$$
 \dot W(t)W(t)^*=\frac{\pi}{2l}\sum_{j=1}^l(D_j-D_j^*),\qquad
 \left\|\sum_{j=1}^lD_j\right\|^2
      =\left\|\sum_{j=1}^l D_jD_j^*\right\|\le l .
$$
Then $\|W(1)-W(0)\|\le\pi/\sqrt l$, giving \eqref{shiftmatch}
with $W=W(0)$.

\step{3} Along $n=2,4,8,\ldots$ take $v_2=1_F$ and
$v_{2n}=v_nW^*$ with the unitary in \eqref{shiftmatch}.
The errors $\pi\sqrt{2/n}$ are summable and conjugation by
$v_n$ is eventually constant on each $p_kFp_k$. So the
following limits exist in norm and define $T_i$ and an embedding $\iota$ of $J$ in $F$.
$$
  T_i=\lim_n v_nT_{i,n}v_n^*,\qquad
  \iota(x)=\lim_n v_nxv_n^*\quad(x\in J).
$$
On $p_kFp_k$, multiplication on either side by $T_{i,n}$
agrees with multiplication by $S_i$ for $n\ge k$. Hence,
$$
       T_i\iota(x)=\iota(S_ix),\qquad
       \iota(x)T_i=\iota(xS_i)\qquad(x\in J).
$$
That is,
 $\iota(J)$ is an ideal in $C^*(1_F,\iota(J),T_1,T_2)$.
It is essential. Indeed a tracial state $\tau$ of $F$ is
faithful and $\tau(1_F-\iota(p_k))=\tau(h_k)\le3^{-k}$, since
$h_{k+1}^{\oplus3}\precsim h_k$. If $x\iota(J)=0$, then
$\tau(x^*x)\le3^{-k}\|x\|^2$ for every $k$, so $x=0$.
The action on this ideal identifies the generated algebra with
$K$ in $\Mcal(J)$.
\end{proof}

\subsection{An extension of the Cuntz algebra}

We need an extension which embeds in $F$ and admits a
decreasing sequence of corners inducing the identity on the
quotient. The first property gives $\psi$, and the second
allows us to lift the isometry implementing $\theta$ after
restricting its domain.

\begin{lemma}\label{aux}
There is a unital extension
$$
      0\longrightarrow I\longrightarrow H
           \xrightarrow{\pi}\OO_2\longrightarrow0
$$
by a simple nonunital essential AF ideal, an embedding $H\to F$
and an endomorphism $\delta$ of $H$ with $\pi\delta=\pi$
such that $1_H-\delta^k(1_H)$ form an approximate identity for $I$.
\end{lemma}
\begin{proof}
Since $\eta(p_k)=p_{k+1}-a_0$, the restriction of $\eta$
to $J$ is nondegenerate into $(1-a_0)J(1-a_0)$. Its strict
extension $\Delta\colon\Mcal(J)\to\Mcal(J)$ satisfies
$$
              \Delta(1)=1-a_0,\qquad \Delta(S_i)=S_i-z_i a_1 .
$$
Set $R=1-S_1S_1^*$ and $I=RJR$. The projection $R$ commutes
with the $a_n$, and
$$
 a_nR=\eta^n(a_0-z_1a_1z_1^*)\ge z_{2,n}z_{2,n}^*\ne0,\qquad
 \Delta^k(R)=R(1-p_k).
$$
That is, $I$ is simple, AF and essential in $R\Mcal(J)R$.
The projections $Rp_k$ form a strictly increasing approximate
identity, so $I$ is nonunital.

In the quotient $K/J$ let $s,t,p$ be the images of
$S_1,S_2,R$. Then $s,t$ are isometries with orthogonal
ranges. Write $e=1-ss^*-tt^*$. Since $p=tt^*+e$, the elements
$$
           b_1=tst^*+te,\qquad b_2=t^2t^*+e
$$
belong to $p(K/J)p$. The relations $s^*t=es=et=0$ give
$$
 b_i^*b_j=\delta_{ij}p,\qquad
 b_1b_1^*=t(ss^*+e)t^*,\qquad b_2b_2^*=t^2(t^*)^2+e .
$$
The range projections sum to $p$, so $C^*(b_1,b_2)$ is a
unital copy of $\OO_2$ in this corner.

Take $H$ to be its inverse image under $RKR\to p(K/J)p$.
The kernel is $I$ and Lemma~\ref{afshift} embeds $H$ in
$F$. Since $\Delta$ preserves $K,J$, induces the identity
on $K/J$ and satisfies $\Delta(R)\le R$, its restriction
$\delta$ to $H$ has the required properties.
\end{proof}

\subsection{The lift and the full homomorphism}

\begin{proof}[Proof of Proposition~\ref{prop:fullmap}]
\step{1} Let $D_\infty=\varinjlim(D,\theta)$ with canonical
embeddings $j_n$. The automorphism $\xi j_n=j_n\theta$ has
inverse $j_n(x)\mapsto j_{n+1}(x)$. In
$D_\infty\rtimes_\xi\Z$ let $p=j_0(1_D)$ and let $U$
implement $\xi$. Since $UpU^*=j_0(f_1)\le p$, $Up$ is an
isometry in the $p$-corner. Embed this separable unital nuclear
corner unitally in $\OO_2$ by \cite{KP}. Identifying $D$
with the image of $j_0(D)$, we obtain an isometry $v$ with
$$
             vv^*=f_1,\qquad vxv^*=\theta(x)\quad(x\in D).
$$

Take $L=\pi^{-1}(D)$ in Lemma~\ref{aux} and $\rho=\pi|_L$.
The rows in the following diagram are exact.
$$
\begin{CD}
 0 @>>> I @>>> L @>{\rho}>> D @>>> 0\\
 @. @| @VVV @VVV @.\\
 0 @>>> I @>>> H @>{\pi}>> \OO_2 @>>> 0 .
\end{CD}
$$
By naturality the boundary map $K_1(D)\to K_0(I)$ factors
through $K_1(\OO_2)=0$. The other boundary map vanishes since
$K_1(I)=0$. As $I$ and $D$ have real rank zero and stable
rank one, Lin and R\o rdam \cite[Proposition~4]{LR} give
$\RR(L)=0$ and $\sr(L)=1$. The upper row gives separability
and nuclearity. Neither $I$ nor $D$ has a nonzero
finite-dimensional representation, so neither does $L$.

\step{2} We lift orthogonal equivalent projections $r,s\in D$
with $r\ne0$. Lift $r$ to a projection $a\in L$ by
Remark~\ref{rem:ranks}, and a partial isometry from $r$ to $s$
to $x\in(1-a)La$. Since $a-x^*x\in aIa$, an approximate
identity of projections in $aIa$ gives a projection $b_0$
there such that $c=a-b_0$ satisfies $\|c-cx^*xc\|<1$.
Then $t=xc(cx^*xc)^{-1/2}$, with inverse in $cLc$, satisfies
$$
     t^*t=c\le a,\qquad tt^*\le1-a,\qquad \rho(c)=r,\quad\rho(tt^*)=s .
$$
Applying this to $1_D-q_0,q_0$ gives lifts $q_1,q_2$.
For $q=1_L-q_1$ we have
$$
    \rho(q)=q_0,\qquad 1_L-q=q_1\sim q_2\le q,\qquad
                          1_L\precsim q^{\oplus2}.
$$
Likewise lift $f_1,f_2$ to orthogonal equivalent projections
$c_1,c_2$. By Remark~\ref{rem:ranks} lift $w$ to a projection
$W$ in the corner $(1-c_1-c_2)L(1-c_1-c_2)$.

\step{3} Since $f_1v=v$, lift $v$ to $Y\in c_1H$.
Set $P_n=\delta^n(1_H)$. Since $Y^*Y-1_H\in I$ and
$1_H-P_n$ is an approximate identity for $I$, we have
$\|P_nY^*YP_n-P_n\|\to0$. For large $n$, take
$$
 V=YP_n(P_nY^*YP_n)^{-1/2},\qquad \gamma(x)=V\delta^n(x)V^*
                                                      \quad(x\in L),
$$
with inverse in $P_nHP_n$. Then $V^*V=P_n$, $VV^*\le c_1$
and $\pi(V)=v$. Thus, $\gamma$ is a homomorphism and
$\pi(\gamma(x))=v\rho(x)v^*=\theta(\rho(x))$, so
$\gamma(L)\subset c_1Lc_1$.

\step{4} Since $I$ is simple and essential, the ideal generated
by $W$ contains $I$. Its image contains the full projection
$w$, so $W$ is full. Then $WLW$ has no nonzero
finite-dimensional representations. Indeed $L$ is a full
corner of $M_k(WLW)$ for some $k$, and a nonzero
representation of $WLW$ amplified to this matrix algebra
is nonzero on the corner.

Since $\RR(WLW)=0$, fix a unital embedding
$\kappa\colon F\to WLW$ and take $\psi$ to be the composite
$$
 L\ \lhook\joinrel\longrightarrow H\
 \lhook\joinrel\longrightarrow F
 \xrightarrow{\eta} F\xrightarrow{\kappa}WLW\subset L .
$$
For $x\ne0$ the ideal generated by $\psi(x)$ contains
$\kappa(F)$ by simplicity of $F$, hence contains $W$.
This gives \eqref{fullness}. Since $c_1\perp W$, the sum
$\Phi=\gamma+\psi$ is a homomorphism. It is injective since
$\psi$ is injective and $\psi(1_L)\Phi(x)\psi(1_L)=\psi(x)$.
For $b=\psi(1_L)\le\kappa(h)$, we have
$b^{\oplus2}\precsim W$ since $h^{\oplus3}\precsim1_F$.
Consequently
$$
   \rho(b)^{\oplus2}\precsim w,\qquad
   \Phi(1_L)^{\oplus2}\precsim c_1^{\oplus2}\oplus b^{\oplus2}
                    \precsim c_1+c_2+W\le1_L .\qedhere
$$
\end{proof}

\section{The proof of Theorem~\ref{main} and its consequences}\label{sec:limit}

\subsection{The inductive limit}

We retain the notation of Proposition~\ref{prop:fullmap}.

\begin{lemma}\label{lem:sums}
For $T_n=\bigoplus_{j=0}^n\Phi^j(q)$, $n\ge0$, we have
$$
           T_n\precsim1_L^{\oplus2},\qquad
           \Phi^n(1_L)\not\precsim T_n .
$$
\end{lemma}
\begin{proof}
Since $T_0=q\le1_L$, the first assertion follows by induction
from \eqref{sizing} and
$$
   T_{n+1}=q\oplus\Phi(T_n)
          \precsim1_L\oplus\Phi(1_L)^{\oplus2}\precsim1_L^{\oplus2}.
$$
Thus, a single copy of $w$ suffices for the entire sum, since
$\rho\psi(T_n)\precsim\rho\psi(1_L)^{\oplus2}\precsim w$.
As $\rho\Phi=\theta\rho+\rho\psi$ is an orthogonal sum,
$$
 \rho(T_{n+1})\sim q_0\oplus\theta(\rho(T_n))\oplus\rho\psi(T_n)
               \precsim q_0\oplus\theta(\rho(T_n))\oplus w .
$$
Induction now gives
$$
 \theta^n(1_D)\le\rho(\Phi^n(1_L)),\qquad
 \rho(T_n)\precsim\bigoplus_{j=0}^n
             \big(\theta^j(q_0)\oplus\theta^j(w)\big).
$$
Hence, $\Phi^n(1_L)\precsim T_n$ would contradict \eqref{ob}.
\end{proof}

\begin{proof}[Proof of Theorem~\ref{main}]
Let $J_0=\varinjlim(L,\Phi)$ with canonical embeddings $\iota_j$.
Then $\alpha\iota_j=\iota_j\Phi$ defines an automorphism with
inverse $\iota_j(x)\mapsto\iota_{j+1}(x)$. The limit is
separable and nuclear, with real rank zero and stable rank one
\cite{Bla,BP}. By \eqref{fullness} and orthogonality, $\Phi(x)$
is full for $x\ne0$. A nonzero ideal of $J_0$ meets some
stage nontrivially, since otherwise the quotient map is isometric
on the dense union. It therefore contains every subsequent
stage. Then $J_0$ is simple.

Denote $g=\iota_0(1_L)$ and $e=\iota_0(q)$. Then
$0\ne e\le g$ and
$$
 \alpha(g)=\iota_0(\Phi(1_L))\le g,\qquad
           \alpha(g)^{\oplus2}\precsim g\precsim e^{\oplus2}
$$
by Proposition~\ref{prop:fullmap}. If
$g\precsim\bigoplus_{j=0}^n\alpha^{-j}(e)$, then
$\alpha^{-j}(e)=\iota_j(q)$ and continuity of $V$
\cite[\S5.2.4]{Bla} give, at some stage $k\ge n$,
$$
       \Phi^k(1_L)\precsim \bigoplus_{j=0}^n\Phi^{k-j}(q)
                        \precsim T_k ,
$$
contrary to Lemma~\ref{lem:sums}. Proposition~\ref{prop:criterion}
therefore gives the required algebra
$$
           B=g\big(C(\Omega,J_0)\rtimes_{\widetilde\alpha}\Z\big)g .\qedhere
$$
\end{proof}

\subsection{Weak cancellation and finite corners}

Following Brown and Pedersen \cite[\S2]{BPwc}, $A$ has
\emph{weak cancellation} if projections generating the same
ideal $I$ in $A$ are equivalent whenever their classes in
$K_0(I)$ agree. We say that $A$ has \emph{stable weak
cancellation} if every $M_n(A)$ has weak cancellation.

\begin{corollary}\label{swc}
The algebra $B$ fails weak cancellation and hence stable weak cancellation.
\end{corollary}
\begin{proof}
Since $1_B$ is properly infinite, choose an isometry $s\in B$
with $ss^*<1_B$. Take
$$
                p=ses^*,\qquad p'=p+1_B-ss^* .
$$
Both projections are full by simplicity, and $[p']=[p]$ in
$K_0(B)$ since $ss^*\sim1_B$. As $p\sim e$ is finite and
$p<p'$, we have $p\not\sim p'$.
\end{proof}

\begin{corollary}\label{corners}
In the algebra $B$ of Theorem~\ref{main} there are projections
$1_B>p_1>p_2>\cdots>0$ such that, for $D_n=p_nBp_n$,
$$
      M_n(D_n)\ \text{is finite},\qquad
      M_{n+1}(D_n)\ \text{is properly infinite}.
$$
Each $D_n$ is a simple separable unital finite nuclear
$C^*$-algebra of real rank zero which fails stable weak cancellation.
\end{corollary}
\begin{proof}
Take $p_1=e$ by Theorem~\ref{main}. For $n\ge2$, set
$p=p_{n-1}$, so that $p$ is finite and $p^{\oplus n}$
is properly infinite. By \cite[Corollary~2.4]{ER} the simple
infinite-dimensional corner $pBp$ of real rank zero contains
a unital copy of $(M_2\oplus M_3)^{\otimes k}$ with $2^k\ge n^2$.
Let $t$ be the sum of the first $n$ minimal diagonal projections
in each summand, taken over all summands. Enumerating the remaining
ones as $r_1,\ldots,r_\ell$, we have
$$
    p=t+\sum_{i=1}^{\ell}r_i,\qquad
    t^{\oplus n}\precsim p,\qquad r_i^{\oplus n}\precsim t .
$$
Take $c_0=t$ and $c_i=c_{i-1}+r_i$. Then $c_0^{\oplus n}$
is finite and $c_\ell^{\oplus n}$ is infinite. At the first
$i$ with $c_i^{\oplus n}$ infinite,
$$
 c_i^{\oplus n}\sim c_{i-1}^{\oplus n}\oplus r_i^{\oplus n}
                  \precsim c_{i-1}^{\oplus(n+1)} .
$$
Thus, $p_n=c_{i-1}<p$ has finite $n$-fold sum and properly
infinite $(n+1)$-fold sum by Remark~\ref{full}.

Each $D_n$ is a full corner of $B$ and inherits simplicity,
separability, nuclearity and real rank zero. Since
$1_B\precsim p_n^{\oplus k}$ for some $k$, $B$ is isomorphic
to a corner of $M_k(D_n)$. The projections of
Corollary~\ref{swc} remain full and have equal $K_0$-classes
there. They remain inequivalent, since any implementing partial
isometry would lie in the corner. Hence, $D_n$ fails stable
weak cancellation.
\end{proof}

\section*{AI Statement}
ChatGPT was used to assist with drafting and editing the manuscript,
including the formulation of proofs and the checking of estimates.

\raggedbottom


\begin{thebibliography}{99}
\setlength{\itemsep}{.13em plus .05em minus .03em}

\bibitem{AL}
M. Alboiu and J. Lutley,
\emph{The stable rank of diagonal ASH algebras and crossed products
by minimal homeomorphisms},
\href{https://doi.org/10.17879/23049547771}{M\"unster J. Math.
\textbf{15} (2022), 167--220}.

\bibitem{AS}
R.~J. Archbold and J.~S. Spielberg,
\emph{Topologically free actions and ideals in discrete $C^*$-dynamical systems},
Proc. Edinburgh Math. Soc. (2) \textbf{37} (1994), 119--124.

\bibitem{Arv}
W. Arveson,
\href{https://doi.org/10.1215/S0012-7094-77-04414-3}{\emph{Notes on extensions
of $C^*$-algebras}}, Duke Math. J. \textbf{44} (1977), 329--355.

\bibitem{Bla}
B. Blackadar,
\emph{$K$-theory for operator algebras}, second ed.,
Math. Sci. Res. Inst. Publ. \textbf{5}, Cambridge Univ. Press,
Cambridge, 1998.

\bibitem{Bro}
L.~G. Brown,
\emph{Interpolation by projections in $C^*$-algebras of real rank zero},
J. Operator Theory \textbf{26} (1991), 383--387.

\bibitem{BP}
L.~G. Brown and G.~K. Pedersen,
\emph{$C^*$-algebras of real rank zero},
J. Funct. Anal. \textbf{99} (1991), 131--149.

\bibitem{BPwc}
L.~G. Brown and G.~K. Pedersen,
\href{https://doi.org/10.1016/j.jfa.2014.04.003}{\emph{Non-stable
$K$-theory and extremally rich $C^*$-algebras}},
J. Funct. Anal. \textbf{267} (2014), 262--298.

\bibitem{Cun}
J. Cuntz, \emph{The internal structure of simple $C^*$-algebras},
in \emph{Operator Algebras and Applications}, Part~I (Kingston,
Ont., 1980), Proc. Sympos. Pure Math. \textbf{38}, Amer. Math.
Soc., Providence, RI, 1982, 85--115.

\bibitem{DK}
T. Downarowicz and S. Kasjan,
\emph{Odometers and Toeplitz systems revisited in the context
of Sarnak's conjecture}, Studia Math. \textbf{229} (2015), 45--72.

\bibitem{ER}
G.~A. Elliott and M. R\o rdam,
\emph{Perturbation of Hausdorff moment sequences, and an application
to the theory of $C^*$-algebras of real rank zero},
in \emph{Operator Algebras, The Abel Symposium 2004},
Abel Symp. \textbf{1}, Springer, Berlin, 2006, 97--115.
Numbering as in \href{https://arxiv.org/abs/math/0502239}{arXiv:math/0502239}.

\bibitem{GK}
J. Giol and D. Kerr,
\href{https://doi.org/10.1515/CRELLE.2010.012}{\emph{Subshifts and perforation}},
J. Reine Angew. Math. \textbf{639} (2010), 107--119.

\bibitem{GJS}
G. Gong, X. Jiang and H. Su,
\href{https://doi.org/10.4153/CMB-2000-050-1}{\emph{Obstructions to
$\JS$-stability for unital simple $C^*$-algebras}},
Canad. Math. Bull. \textbf{43} (2000), 418--426.

\bibitem{HP}
I. Hirshberg and N.~C. Phillips,
\emph{Radius of comparison and mean cohomological independence dimension},
Adv. Math. \textbf{406} (2022), Paper No.~108563.

\bibitem{KS}
I. Kachkovskiy and Y. Safarov,
\href{https://arxiv.org/abs/1403.2021}{\emph{Distance to normal elements
in $C^*$-algebras of real rank zero}},
J. Amer. Math. Soc. \textbf{29} (2016), 61--80.

\bibitem{KP}
E. Kirchberg and N.~C. Phillips,
\emph{Embedding of exact $C^*$-algebras in the Cuntz algebra $\mathcal O_2$},
J. Reine Angew. Math. \textbf{525} (2000), 17--53.

\bibitem{LP}
H. Lin and N.~C. Phillips,
\href{https://doi.org/10.1515/CRELLE.2010.029}{\emph{Crossed
products by minimal homeomorphisms}},
J. Reine Angew. Math. \textbf{641} (2010), 95--122.

\bibitem{LR}
H. Lin and M. R\o rdam,
\href{https://doi.org/10.1112/jlms/51.3.603}{\emph{Extensions of
inductive limits of circle algebras}},
J. London Math. Soc. (2) \textbf{51} (1995), 603--613.

\bibitem{LW}
E. Lindenstrauss and B. Weiss,
\emph{Mean topological dimension},
Israel J. Math. \textbf{115} (2000), 1--24.

\bibitem{MS}
J.~W. Milnor and J.~D. Stasheff, \emph{Characteristic classes},
Ann. of Math. Stud. \textbf{76}, Princeton Univ. Press, Princeton,
NJ, 1974.

\bibitem{RiK}
M. A. Rieffel,
\href{https://jot.theta.ro/jot/archive/1987-017-002/1987-017-002-005.pdf}{\emph{The
homotopy groups of the unitary groups of non-commutative tori}},
J. Operator Theory \textbf{17} (1987), 237--254.

\bibitem{Ror}
M. R\o rdam,
\href{https://doi.org/10.1007/BF02392697}{\emph{A simple
$C^*$-algebra with a finite and an infinite projection}},
Acta Math. \textbf{191} (2003), 109--142.

\bibitem{R05}
M. R\o rdam,
\emph{$C^*$-algebras of real rank zero}, in \emph{$C^*$-Algebren},
\href{https://doi.org/10.4171/OWR/2005/41}{Oberwolfach Rep.
\textbf{2} (2005), no.~3, 2326--2328}.

\bibitem{RorRR}
M. R\o rdam,
\emph{The real rank of certain simple $C^*$-algebras}, in \emph{Advances in
Operator Algebras and Mathematical Physics}, Theta Ser. Adv. Math.
\textbf{5}, Theta, Bucharest, 2005, 197--206.

\bibitem{STW}
C. Schafhauser, A. Tikuisis and S. White,
\emph{Nuclear $C^*$-algebras: 99 problems},
M\"unster J. Math., to appear.
\href{https://arxiv.org/abs/2506.10902}{arXiv:2506.10902}.

\bibitem{Su}
Y. Suzuki,
\emph{Almost finiteness for general \'etale groupoids and its
applications to stable rank of crossed products},
Int. Math. Res. Not. IMRN (2020), no.~19, 6007--6041.

\bibitem{V}
J. Villadsen,
\emph{Simple $C^*$-algebras with perforation},
J. Funct. Anal. \textbf{154} (1998), 110--116.

\end{thebibliography}
\end{document}